\documentclass{article}
\usepackage{amsmath, amssymb, amsthm, amsfonts, bm}
\usepackage{bbm}
\usepackage{parskip}
\usepackage{xparse,graphicx, color}
\usepackage{caption,float}
\usepackage{booktabs}
\usepackage[square,numbers]{natbib}
\usepackage{hyperref}
\hypersetup{hidelinks}
\usepackage{microtype}
\usepackage{cleveref}
\usepackage{algorithm}
\usepackage{algpseudocode}
\title{Identifiability of Archimedean copulas under dependent censoring: bounded radial laws and finite atomic estimation}
\author{
Santiago Jimenez\thanks{Federal University of Pernambuco, Brazil.}
\and
Oskar Laverny\thanks{Aix Marseille Univ, INSERM, IRD, SESSTIM, ISSPAM, Marseille, France. Email: \texttt{oskar.laverny@univ-amu.fr}.}
}

\newtheorem{proposition}{Proposition}
\newtheorem{lemma}{Lemma}
\newtheorem{theorem}{Theorem}
\newtheorem{definition}{Definition}
\newtheorem{corollary}{Corollary}

\theoremstyle{definition}
\newtheorem*{example}{Example}

\theoremstyle{plain}

\crefname{parametrisation}{parametrisation}{parametrisations}
\Crefname{parametrisation}{Parametrisation}{Parametrisations}
\crefname{assumption}{assumption}{assumptions}
\Crefname{assumption}{Assumption}{Assumptions}

\begin{document}

\maketitle

\begin{abstract}
We study the dependence between an event time and a censoring time under
dependent censoring. Because the observed data do not identify their joint
distribution without additional assumptions, we consider a flexible class of
Archimedean copulas whose generators are obtained from bounded radial
distributions through the Williamson transform. After normalising the radial
endpoint, we establish identification under either the Archimedean distribution
or survival copula convention, fixed in advance,
at fixed Williamson order under a finite inverse radial moment and
lower-boundary marginal identification conditions. Two
counterexamples show that neither marginal identification nor the inverse
moment condition can simply be discarded from this sufficient framework.
For finitely atomic radial distributions and a joint maximum likelihood
estimator, we study its finite-sample behaviour. The simulations cover correct
specification, misspecification of the number of atoms, and atomic
approximations of a continuous radial distribution. They indicate improving
functional estimation as the sample size increases, while also exposing the
non-convexity and numerical difficulty of the likelihood optimisation. An
application to SEER pancreatic cancer data illustrates the resulting
flexibility--parsimony trade-off: under log-normal margins, a finite radial
model improves the attained likelihood and AIC relative to classical copulas.

\end{abstract}

\section{Introduction}

Dependent censoring arises when the event time of interest and the censoring
time are not independent. Observing only the minimum and the failure
indicator does not in general identify their joint law
\citep{tsiatisNonidentifiabilityAspectProblem1975,wang2012nonidentifiability}.
One classical strategy specifies the copula and recovers the marginal
survival distributions by copula-graphic methods
\citep{zheng1995copulagraphic,rivest2001martingale}. A second strategy
jointly models dependence and margins under parametric assumptions.
Examples includes the fully parametric identification framework of \citet{czado2023dependent,deresa2020flexible,deresa2020multivariate},
extensions to left truncation \citep{deresa2022lefttruncation}, or
distributional copula regression fitted by boosting \citep{stromer2025boosting}.
With a parametric dependence family, identification may also be possible
when only one marginal distribution is structurally specified
\citep{wang2023exponential,lo2023parametric,lo2024single}.

Recent work has relaxed marginal assumptions through semiparametric
constructions \citep{deresa2021semiparametric}, Cox regression
\citep{deresa2024cox}, transformation models
\citep{deresa2025transformation,yu2026transformed}, and cure models
\citep{delhelle2025cure}; see \citet{crommen2025recent} for a recent review.
A complementary route uses variation in observed covariates to identify
dependence \citep{heckman1989identifiability,hiabu2025exclusion}.
In particular, \citet{tedesco2026nonparametric} recently 
established nonparametric identification of a strict Archimedean survival
copula and its margins over the observable range under an exclusion
restriction: a covariate changes the censoring distribution but neither
the event distribution nor the copula. Its continuous-covariate result uses overlapping ranges of the observed
survival functions; its categorical-covariate result instead uses a
nonzero boundary derivative of the additive generator and separation
between two groups. Our model uses restrictions on the marginal
families and the radial representation, without requiring any excluded
covariate.

Functional identification of Archimedean generators is not entirely new
in competing risks. \citet{schwarz2013identifiability} establish
identification results including a class of strict Archimedean copulas
with known identical margins and a nonzero boundary derivative of
the additive generator (Theorem~2.3), as well as parametric non-strict
families (Corollary~2.6). The equal-margin case is related to
identification from diagonal sections
\citep{wysocki2012diagonal,erdely2014frank}. Our argument allows
different and initially unknown parametric margins and identifies a
non-strict generator from its values on the resulting marginal curve,
rather than assuming that the diagonal is observed.

Other developments address different aspects of dependence flexibility.
DCSurvival \citep{zhang2024dcsurvival} jointly fits margins and a neural
Archimedean survival copula using mixtures of exponentials, whereas the
bounded-radial generators considered here vanish at a finite argument
and need not be completely monotone. Flexible copula models for paired
survival outcomes \citep{adatorwovor2026flexible} and direct estimation
of Archimedean generators from separately censored bivariate observations
\citep{michaelides2025simulations,michaelides2026parametric} concern
observation schemes distinct from observing only the minimum of the two
times whose dependence is modelled.

A separate structural approach permits positive probability of
simultaneous failures through Marshall--Olkin common shocks
\citep{escobar2024dependent,helali2026extended}. \citet{chen2026shock} establish identification with partially activated
shocks under a specified parametric copula and marginal families,
using the same binary observation scheme with ties assigned to the
event. In a max-stable survival model, \citet{gueye2026maxstable}
obtain only partial identification of certain components under binary
observations. In paired survival data,
\citet{zhang2027frailty} combine shared gamma frailty and common shocks
with an unspecified common baseline cumulative hazard. Unlike those
common-shock models, our class can include singular copulas without
positive probability of ties between the two latent times.

The Williamson radial-simplex representation of Archimedean copulas
\citep{williamson1956multiply,mcneil2009multivariate} provides a
functional parametrisation of dependence. Inference based on this
representation with copula observations has been studied by
\citet{genest2011inference}, and finite-support approximation of radial
laws and convergence of the corresponding Archimedean copulas have
been investigated by \citet{bacigal2017approximation} and
\citet{kasper2024convergence}. The radial representation and its
discretisation are therefore not themselves the novelty of this work.
The question is whether the resulting flexible dependence class can
be identified when only censored observations are available.

Our main contribution is a functional identification result: a bounded
radial support and a finite inverse radial moment, together with identification of both parametric margins, suffice to
identify the entire joint model from $(Y,\Delta)$ alone.
At fixed Williamson order this also identifies the radial law, under
either the Archimedean distribution or survival copula convention
fixed in advance. The proof uses the copula along the observable
marginal curve and a functional equation, allowing non-differentiable
generators and singular bivariate copulas. Counterexamples clarify
the roles of the marginal and inverse-moment restrictions and the
limitations of stable inversion over richer radial classes.

For estimation we specialise to finitely atomic radial distributions.
After fixing the scale indeterminacy, the atom locations and masses give
a flexible finite-dimensional dependence parameter. We derive the
observed-data likelihood, explore maximum likelihood estimation in a
Monte Carlo study, and illustrate the fitted dependence structure on
a SEER pancreatic cancer cohort in comparison with standard
one-parameter copula benchmarks. 

The remainder of the paper is organised as follows. Section~2 introduces
the dependent-censoring model, the radial Archimedean construction, and the
identifiability argument. Section~3 defines the maximum likelihood estimator,
Section~4 presents the simulation study, and Section~5 gives the SEER
application. Section~6 discusses the main findings and limitations.

\section{Model and identifiability}
\label{sec:model_identifiability}

\subsection{Dependent censoring model}

Let $T$ denote the non-negative survival time of interest and let $C$ denote
the censoring time. Under right censoring, the pair $(T,C)$ is not observed
directly. The available data are

\[
Y = \min(T,C)
\]

and

\[
\Delta = \mathbf{1}_{\{T \leq C\}},
\]

where $\mathbf{1}_{A} = 
\begin{cases}
1, & \text{if } A, \\
0, & \text{else.}
\end{cases}$ denotes the indicator function. The variable $Y$ represents the observed follow-up time, while the censoring indicator $\Delta$ identifies whether the event time is observed.

For an i.i.d. sample of size $n$, the observed data are

\[
\left\{(Y_i,\Delta_i),\; i=1,\ldots,n\right\}.
\]

Classical survival analysis often assumes that $T$ and $C$ are independent,
which justifies standard procedures such as the Kaplan--Meier estimator and
the Cox proportional hazards model. This assumption is restrictive in many
applications. For instance, patients with a poor prognosis may be more likely to
withdraw from a study, or patients in worse health may receive priority for
transplantation, inducing dependence between the censoring and event
mechanisms. In such situations, censoring is said to be \emph{informative} or
\emph{dependent}; further examples are reviewed by
\citet{crommen2025recent}.

Let $F_T,F_C$ denote the marginal distribution functions and let
$S_j=1-F_j$ denote the corresponding survival functions ($j=T,C$).
By Sklar's theorem \citep{sklarFonctionsRepartitionDimension1959}, we split
the joint distribution into the marginals and the \emph{distribution copula}
$\mathcal C$ through:
\begin{equation}
\mathbb P(T\leq t,C\leq c)=\mathcal C\{F_T(t),F_C(c)\}.
\label{eq:joint-cdf}
\end{equation}
Its associated survival copula is
$\overline{\mathcal C}(u,v)=u+v-1+\mathcal C(1-u,1-v)$, yielding the equivalent caracterisation:
\begin{equation}
\mathbb P(T>t,C>c)
=\overline{\mathcal C}\{S_T(t),S_C(c)\}.
\label{eq:joint-survival}
\end{equation}

The central difficulty is identifiability. Since $(T,C)$ is never observed
simultaneously, the distribution of $(Y,\Delta)$ contains only partial
information about the joint distribution of $(T,C)$. As shown by
\citet{tsiatisNonidentifiabilityAspectProblem1975}, the observable distribution
does not determine the latent joint distribution in a fully nonparametric
framework: distinct dependence structures may induce the same distributions for $(Y,\Delta)$. Hence the obstacle is structural, not merely a matter of sample size or
estimation accuracy. Introducing a copula does not remove this difficulty by
itself; additional modelling assumptions are needed to recover the dependence
parameter from the observed data.

On the other hand, well-chosen structural restrictions can recover identification.
\citet{czado2023dependent} establish identification for several classical
parametric copula families and suitable parametric margins. We use the
same observational setting and develop an identification result for
radial Archimedean dependence.

\subsection{Archimedean copulas and Williamson transforms}

An Archimedean copula is specified by a univariate function, called its
\emph{generator} \citep{nelsenIntroductionCopulas2006,durantePrinciplesCopulaTheory2015}.
We use its Williamson representation to model dependence through a radial law.

\begin{definition}[$d$-monotone Archimedean generator]
Fix $d\geq 2$. A function $\psi:[0,\infty)\rightarrow[0,1]$ is called a
$d$-monotone Archimedean generator if it is continuous on $[0,\infty)$,
strictly decreasing wherever positive, and satisfies
\[
\psi(0)=1
\qquad \text{and} \qquad
\lim_{t\to\infty}\psi(t)=0.
\]
It is differentiable up to order $d-2$ and satisfies
\[
(-1)^k \psi^{(k)}(x)\geq 0,
\qquad
k=0,\ldots,d-2,
\]
for all $x>0$, and
\(
(-1)^{d-2}\psi^{(d-2)}(x)
\)
is both non-increasing and convex.
\end{definition}

We will denote the generalised inverse of $\psi$ (with $\inf\varnothing=\infty$ and
$\psi(\infty)=0$) by
\[
\eta(u) = \psi^{-1}(u)
=
\inf\{t\geq 0:\psi(t)\leq u\}.
\]

By \citet{mcneil2009multivariate}, a $d$-monotone generator $\psi$
defines a $d$-dimensional Archimedean copula through
\[
\mathcal C(u_1,\ldots,u_d)
=
\psi\!\left(
\eta(u_1)+\cdots+\eta(u_d)
\right)
.
\]

The statistical model is bivariate throughout. The integer $d$ denotes
the Williamson order: a $d$-monotone generator also defines the
bivariate copula $\mathcal C(u,v)=\psi\{\eta(u)+\eta(v)\}$, obtained
by taking the first two coordinates of the $d$-dimensional copula.
In particular, $d>2$ does not introduce additional latent times.

We follow the convention of \citet{mcneil2009multivariate}: the
Archimedean generator is the decreasing map
$\psi:[0,\infty)\to[0,1]$. In parts of the dependent-censoring literature,
including \citet{czado2023dependent}, the word generator is instead used for
the inverse map
\(
\eta(u)
=
\psi^{-1}(u)
\).

\begin{definition}[Williamson transform $\mathcal{W}_d$ \citep{williamson1956multiply}]
Let $R$ be a strictly positive random variable with distribution function $F_R$. The
Williamson $d$-transform of $F_R$ is defined by

\[
\mathcal{W}_d(F_R)(t)
=
\mathbb{E}
\left[
\left(
1-\frac{t}{R}
\right)_+^{d-1}
\right]
=
\int_t^{\infty}
\left(
1-\frac{t}{r}
\right)^{d-1}
\, dF_R(r),
\qquad
t\ge 0.
\]

Here,

\[
(x)_+
=
\max(x,0).
\]

\end{definition}

\begin{proposition}[Williamson representation~\cite{mcneil2009multivariate}]
     
\begin{itemize}
     \item \textbf{Validity.} If $R$ is a strictly positive random variable, then, for any $d \ge 2$, $\mathcal W_d(F_R)$ is a $d$-monotone Archimedean generator.
     \item \textbf{Inverse.} If $\psi$ is $d$-monotone, then the associated radial distribution function $F_R$ is recovered for $x>0$ by
\[
F_R(x)
=
1-\sum_{k=0}^{d-2}
\frac{(-1)^k x^k \psi^{(k)}(x)}{k!}
-
\frac{(-1)^{d-1}x^{d-1}
\psi^{(d-1)}_{+}(x)}
{(d-1)!},
\]
Here $\psi^{(d-1)}_+$ is the right derivative of $\psi^{(d-2)}$.
\item \textbf{Injectivity.} For $R_1,R_2$ two strictly positive random variables,
\[
\mathcal{W}_d(F_{R_1}) = \mathcal{W}_d(F_{R_2})
\quad\Longleftrightarrow\quad
F_{R_1}=F_{R_2}.
\]
\item \textbf{Radial-simplex decomposition.} Let $\bm S$ be uniformly distributed on the $(d-1)$-dimensional unit simplex 
\[
\Delta_d
=
\left\{
(s_1,\ldots,s_d)\in\mathbb{R}_+^d :
\sum_{i=1}^{d}s_i = 1
\right\}.
\]

Let $R$ be independent of $\bm S$ and $\psi = \mathcal{W}_d(F_{R})$.
Then the survival copula of $R\bm S$ is the Archimedean copula with generator $\psi$.
Equivalently (since $\phi$ is non-increasing), the random vector $\left(\psi(RS_1),\ldots,\psi(RS_d)\right)$ has this same copula as its distribution copula.

\end{itemize}
\end{proposition}

Rescaling $R$ to $aR$ for $a>0$ changes the generator to
$\psi_{aR}(t)=\psi_R(t/a)$ without changing its copula.
We remove this scale indeterminacy by imposing
$\operatorname{ess\,sup}R=1$ for bounded radial laws.

\subsection{Finite radial copula model}

The following radial class can specify either the distribution or the
survival copula of $(T,C)$, with the convention fixed in advance.

For estimation, we restrict the radial law to finitely many atoms.
We fix the upper-endpoint normalisation by imposing $r_K=1$ and assume
\begin{equation}
R
\sim
\sum_{k=1}^{K}
p_k\,\delta_{r_k},
\label{eq:finite-radial-law}
\end{equation}
where $\delta_{r_k}$ denotes the Dirac measure located at $r_k$, and
\[
0<r_1<r_2<\cdots<r_K=1, 
\qquad
p_k>0,
\text{ and }
\sum_{k=1}^{K}p_k=1.
\]

The corresponding Williamson generator is therefore

\begin{equation}
\psi(t)
=
\sum_{k=1}^{K}
p_k
\left(
1-\frac{t}{r_k}
\right)_+^{d-1},
\qquad t\ge0.
\label{eq:finite-williamson-generator}
\end{equation}

The model is parametrised by ordered atom locations and positive masses
subject to the constraints above. We next study identification under
the survival convention for a larger radial class.

\subsection{Identification under the two copula conventions}
\label{sec:id-survival}
\label{sec:radial-identification}

Let $\mathcal C_R$ be the Archimedean copula with generator
$\psi=\mathcal W_d(F_R)$ and inverse $\eta$. We assume
\begin{equation}
 \mathbb P(T>t,C>c)=\mathcal C_R(S_T(t),S_C(c)).
 \label{eq:surv-radial-model}
\end{equation}

For $j\in\{T,C\}$, write $f_{j,\theta}$ for the candidate marginal
density with parameter $\theta\in\Theta_j$. We impose the following
conditions.
\begin{description}
 \item[(A1)] The marginal distribution functions are absolutely continuous
 and strictly increasing on $(0,\infty)$, with $F_j(0)=0$ and
 $F_j(t)\to1$ as $t\to\infty$ for $j=T,C$. Their densities are positive
 almost everywhere in a neighbourhood of zero.
 \item[(A2)] For $j\in\{T,C\}$ and any two candidate parameters
 $\theta,\widetilde\theta\in\Theta_j$,
 \[
 \operatorname*{ess\,lim}_{t\downarrow0}
 \frac{f_{j,\theta}(t)}{f_{j,\widetilde\theta}(t)}=1
 \quad\Longrightarrow\quad
 \theta=\widetilde\theta.
 \]
 The essential limit is taken with respect to Lebesgue measure.
 \item[(A3)] The radial variable satisfies
 \begin{equation}
 \mathbb P(R>0)=1,\qquad \operatorname{ess\,sup}R=1,
 \qquad \mathbb E(R^{-1})<\infty.
 \label{eq:id-radial-conditions}
 \end{equation}
\end{description}
Condition (A2) adapts condition (C1) of \citet{czado2023dependent}
at zero. We use the essential limit because densities are defined
almost everywhere. For continuous positive densities near zero, this
is equivalent to the ordinary limit.

\begin{example}[Log-normal and Weibull margins]
The log-normal and Weibull families satisfy (A2).
For a Weibull density with shape $k>0$ and scale $b>0$,
$f(t)\sim kb^{-k}t^{k-1}$ as $t\downarrow0$. A density
ratio tending to one therefore identifies first the shape
and then the scale.
For log-normal densities, the logarithm of the density ratio
is a polynomial of degree at most two in $\log t$.
Convergence to zero forces equality of the quadratic and
linear coefficients, identifying $\sigma$ and $\mu$, respectively.
\end{example}

Under (A3), $\psi$ is continuous and strictly decreasing from one to
zero on $[0,1]$, and vanishes on $[1,\infty)$. Continuity follows by
dominated convergence. For $0\leq x<y<1$, the integrand decreases
strictly on $\{R>y\}$, an event of positive probability. Also
$\psi(x)>0=\psi(1)$ for $x<1$. Define
\[
 L_R(w)=-\psi'_+(w)
 =(d-1)\int_{(w,1]}\frac{1}{r}
    \left(1-\frac{w}{r}\right)_+^{d-2}\,\mathrm dF_R(r)
 \qquad (0\leq w<1),
\]
and put $L_R(w)=0$ for $w\geq1$. The integral follows by differentiating
from the right, since the absolute difference quotients of the integrand
are bounded by $(d-1)/R$. The same bound gives, by dominated convergence,
\begin{equation}
 L_R(w)\longrightarrow L_R(0)=(d-1)\mathbb E(R^{-1})\in(0,\infty)
 \qquad (w\downarrow0).
 \label{eq:surv-initial-slope}
\end{equation}

\begin{proposition}[Observed subdensities in the survival model]
\label{prop:surv-subdensities}
Let $x(t)=\eta(S_T(t))$, $z(t)=\eta(S_C(t))$ and $s(t)=x(t)+z(t)$.
In \eqref{eq:surv-radial-model}, $\mathbb P(T=C)=0$. Define the
observable subdensities by
\[
 g_\delta(t)=\frac{\mathrm d}{\mathrm dt}
 \mathbb P(Y\leq t,\Delta=\delta),\qquad \delta\in\{0,1\}.
\]
They satisfy, almost everywhere,
\begin{equation}
 g_1(t)=f_T(t)\frac{L_R(s(t))}{L_R(x(t))},
 \qquad
 g_0(t)=f_C(t)\frac{L_R(s(t))}{L_R(z(t))}.
 \label{eq:surv-subdensities}
\end{equation}
In particular $g_1/f_T$ and $g_0/f_C$ have essential limit one at zero.
\end{proposition}
\begin{proof}
First, ties have probability zero. In the radial-simplex representation,
write $(X,Z)=(\eta(S_T(T)),\eta(S_C(C)))$. For $d=2$ and fixed
$R=r$, a tie requires $x(t)+z(t)=r$, which has at most one solution
since $x,z$ increase strictly; $X$ has a continuous conditional law.
For $d\geq3$, $(X,Z)$ given $R=r$ has a density, and the tie set
$\{(x(t),z(t)):t>0\}$ is a graph of two-dimensional Lebesgue measure zero.

For $r>0$, let $k_r(w)=(d-1)r^{-1}(1-w/r)^{d-2}$ for
$0\leq w<r$, and zero otherwise. This is the conditional density of
$X$ given $R=r$ (up to endpoint values), and
$\int k_r(w)\,\mathrm dF_R(r)=L_R(w)$. By the uniform-simplex
representation, for $0<x<r$ and $z\geq0$,
\[
 k_r(x)\,\mathbb P(Z>z\mid X=x,R=r)=k_r(x+z).
\]
For $d=2$ this follows from $Z=r-x$; for $d\geq3$ it follows from
the uniform simplex with remaining radius $r-x$. Integrating the
conditional kernel over $R$ gives the following version of the
conditional survival function, for $0<x<1$:
\[
 \mathbb P(Z>z\mid X=x)=\frac{L_R(x+z)}{L_R(x)}.
\]
Since $X=x(T)$ and $Z=z(C)$ with strictly increasing $x,z$,
disintegration with respect to $T$ gives
$g_1(t)=f_T(t)L_R(s(t))/L_R(x(t))$ almost everywhere. By symmetry
we obtain the expression for $g_0$ in \eqref{eq:surv-subdensities}.
Finally, $x(t),z(t),s(t)\to0$
as $t\downarrow0$. Equation~\eqref{eq:surv-initial-slope} gives the
asserted ratios.
\end{proof}

\begin{lemma}[Linearity under a functional equation]\label{lem:id-rigidity}
Let $H:[0,1]\to\mathbb R$ be continuous, with $H(0)=0$. Suppose that
for each $0<s<1$ there are $a(s),b(s)>0$ satisfying
\begin{equation}
 a(s)+b(s)=s,\qquad H(s)=H(a(s))+H(b(s)).
 \label{eq:id-additivity}
\end{equation}
If $H(s)/s\to\lambda\in\mathbb R$ as $s\downarrow0$, then
$H(s)=\lambda s$ on $[0,1]$.
\end{lemma}
\begin{proof}
Define $G(s)=H(s)/s-\lambda$ for $s>0$ and $G(0)=0$.
Equation~\eqref{eq:id-additivity} gives
\[
 G(s)=\frac{a(s)}sG(a(s))+\frac{b(s)}sG(b(s)).
\]
Fix $0<q<1$. If $M=\max_{[0,q]}|G|>0$, let $s_*$ be the first
point attaining $M$. Since $G(0)=0$, we have $s_*>0$. Both $a(s_*)$
and $b(s_*)$ lie strictly below $s_*$, so
$|G(a(s_*))|<M$ and $|G(b(s_*))|<M$. The triangle inequality then gives
$|G(s_*)|<M$, a contradiction. Thus $G=0$ on $[0,q]$. Letting
$q\uparrow1$ and using continuity proves the claim.
\end{proof}

\begin{theorem}[Identification under the survival convention]
\label{thm:surv-id}
Under (A1)--(A3), the distribution of $(Y,\Delta)$ in
\eqref{eq:surv-radial-model} identifies both marginal parameters
and the normalised radial distribution at fixed Williamson order.
\end{theorem}
\begin{proof}
\emph{Step 1. Identify the margins.}
Suppose two candidates induce the same distribution of $(Y,\Delta)$.
Their corresponding subdensities agree almost everywhere. By
\cref{prop:surv-subdensities}, the factors multiplying each candidate
marginal density tend to one. The ratio of the two candidate densities
for each margin therefore has essential limit one at zero. Condition
(A2) identifies both marginal parameters.

\emph{Step 2. Derive the functional equation.} Denote $\psi_1, \psi_2$ two potential generators, $\eta_1, \eta_2$ their inverses. 
With common margins, equality of the observable survival probabilities
$\mathbb P(Y>t)$ gives, for all $t>0$,
\[
 \psi_1\bigl(\eta_1(S_T(t))+\eta_1(S_C(t))\bigr)
 =
 \psi_2\bigl(\eta_2(S_T(t))+\eta_2(S_C(t))\bigr).
\]
Set $H=\eta_2\circ\psi_1$ on $[0,1]$. The sum inside $\psi_1$ is
continuous and strictly increasing from zero to two. For each
$s\in(0,1)$, let $t_s$ be the unique time at which that sum equals
$s$ and set $a(s)=\eta_1(S_T(t_s))$, $b(s)=\eta_1(S_C(t_s))$.
Both parts are positive and sum to $s$. Applying $\psi_1$ to their
definitions gives $\psi_1(a(s))=S_T(t_s)$ and
$\psi_1(b(s))=S_C(t_s)$. By the definition of $H$, it follows that
\begin{align*}
 \eta_2(S_T(t_s)) &= \eta_2(\psi_1(a(s)))=H(a(s)),\\
 \eta_2(S_C(t_s)) &= \eta_2(\psi_1(b(s)))=H(b(s)).
\end{align*}
Evaluating the equality of the observed survival probabilities at
$t_s$ therefore gives $\psi_1(s)=\psi_2(H(a(s))+H(b(s)))$.
Also, $\psi_2(H(s))=\psi_1(s)$ by the definition of $H$. These
values are positive for $s<1$. Since $\psi_2$ vanishes on
$[1,\infty)$, both arguments must lie below one, where $\psi_2$
is strictly decreasing. Equating the arguments gives
\[
 H(s)=H(a(s))+H(b(s)),\qquad 0<s<1,
\]
which is the functional equation \eqref{eq:id-additivity}.

\emph{Step 3. Identify the generator and radial distribution.}
Since $H(0)=0$ and $\psi_1=\psi_2\circ H$, the right derivatives
at zero give
\[
 \frac{H(s)}s
 =\frac{(1-\psi_1(s))/s}{(1-\psi_2(H(s)))/H(s)}
 \longrightarrow \frac{L_{R_1}(0)}{L_{R_2}(0)}.
\]
By \cref{lem:id-rigidity}, $H(s)=\lambda s$. Since $H(1)=1$,
we have $\lambda=1$. The generators $\psi_1, \psi_2$ thus coincide on $[0,1]$ and both vanish beyond one. Injectivity of the Williamson transform at the
fixed order identifies the radial distribution.
\end{proof}

\begin{theorem}[Identification under the distribution convention]
\label{thm:distribution-id}
Under (A1)--(A3), the distribution of $(Y,\Delta)$ in
\eqref{eq:joint-cdf}, with $\mathcal C=\mathcal C_R$, identifies both
marginal parameters and the normalised radial distribution at fixed
Williamson order.
\end{theorem}
\begin{proof}
Since $\eta(0)=1$ and $\psi$ vanishes on $[1,\infty)$, there is
$\varepsilon>0$ such that
\[
 \mathbb P(T\leq\varepsilon,C\leq\varepsilon)
 =\psi\{\eta(F_T(\varepsilon))+\eta(F_C(\varepsilon))\}=0.
\]
Consequently, on $(0,\varepsilon)$ the observable event and censoring
subdensities equal $f_T$ and $f_C$, respectively, almost everywhere.
For two candidates with the same observable law, take a common such
neighbourhood. Their marginal density ratios equal one almost
everywhere there, so (A2) identifies the margins.

With common margins, the identity
$F_Y(t)=F_T(t)+F_C(t)-\mathcal C_R(F_T(t),F_C(t))$
identifies the copula along the marginal curve. Now
$s(t)=\eta_1(F_T(t))+\eta_1(F_C(t))$ decreases continuously and
strictly from two to zero. For each $s\in(0,1)$, choose its unique
preimage $t_s$ and put $a(s)=\eta_1(F_T(t_s))$ and
$b(s)=\eta_1(F_C(t_s))$. With $H=\eta_2\circ\psi_1$, equality
along the curve gives
\[
 \psi_2\{H(a(s))+H(b(s))\}=\psi_1(s)=\psi_2(H(s))>0.
\]
Strict decrease of $\psi_2$ below one yields
\eqref{eq:id-additivity}. Step~3 of the proof of
\cref{thm:surv-id} then identifies the generator and radial law.
\end{proof}

\begin{corollary}[Finite atomic models]\label{cor:id-finite}
Under either convention fixed in advance, in the finite atomic class
\eqref{eq:finite-radial-law}, the ordered
positive atom locations and masses, including the number of atoms,
are identified. This remains true if the Williamson order $d\geq2$
is unknown but both candidate laws are finitely atomic.
\end{corollary}
\begin{proof}
For fixed $d$, the result follows from
\cref{thm:surv-id,thm:distribution-id} and uniqueness of the
representation by distinct atoms of positive mass. If the orders
$d_j$ may differ, the same proof identifies the generators: the
limit of $H(s)/s$ is now
$(d_1-1)\mathbb E_1(R^{-1})/\{(d_2-1)\mathbb E_2(R^{-1})\}$.
For each finite radial law, sufficiently close to one,
$\psi_j(s)=p_{jK_j}(1-s)^{d_j-1}$. Equality of the generators
forces $d_1=d_2$, reducing the problem to fixed order.
\end{proof}

The last assertion does not extend to general bounded radial laws:
$(1-s)_+^2$ is the Williamson transform of order three of
$\delta_1$ and of order two of the law with distribution function
$F_R(r)=r^2$ for $0\leq r\leq1$. Both laws have finite inverse
moments. In the general class the identified generator therefore need
not identify an unknown Williamson order.

\subsection{Counterexamples and limits of identification}
\label{sec:id-counterexamples}

The following examples show that the preceding sufficient conditions cannot
simply be removed without further assumptions. They apply to both copula
conventions. They do not assert
that each condition is necessary for every possible marginal family
or copula subclass.

\paragraph{Failure without lower-boundary marginal identification.}
For $d=2$ and $R=1$ almost surely, the generator $(1-s)_+$ gives
the lower Fr\'echet bound $\mathcal C(u,v)=\max(u+v-1,0)$, which is
invariant under reflection. For a common strictly increasing continuous margin $F$, we can
write $T=F^{-1}(U)$ and $C=F^{-1}(1-U)$ with $U$ uniform on
$(0,1)$. In particular $Y\leq F^{-1}(1/2)$ and
$\Delta=\mathbf{1}_{\{U\leq1/2\}}$ almost surely.

Consider the two common margins, for $t\geq0$,
\[
F_1(t)=1-e^{-t},\qquad
F_2(t)=1-\exp\left\{-t-\frac{(t-\log 2)_+^3}{3}\right\}.
\]
Both have positive continuous densities on $(0,\infty)$,
coincide on $[0,\log 2]$, and differ above their common median
$\log 2$. Under the same uniform coupling, the minimum only
evaluates the quantile function at $\min(U,1-U)\leq1/2$.
Hence $(Y,\Delta)$ is exactly the same under both models, although
their margins differ. The radial law satisfies
\eqref{eq:id-radial-conditions}; it is the lower-boundary marginal
identification requirement that fails.

\paragraph{Failure without the finite inverse radial moment.}
Even known identical margins do not generally identify an
Archimedean copula from its diagonal. For context, Frank's
condition $\delta_{\mathcal C}'(1-)=2$, where
$\delta_{\mathcal C}(u)=\mathcal C(u,u)$ is the diagonal section, is a sufficient condition
for diagonal identification of an Archimedean copula
\citep{erdely2014frank}. The splitting equation in our setting
generalises this diagonal problem to potentially unequal margins.

Here is an explicit bounded-radial example for $d=2$.
Let $\omega=2\pi/\log 2$, $\epsilon=10^{-4}$, and define
\[
H(s)=s\{1+\epsilon\sin(\omega\log s)\},\quad 0<s\leq1,
\qquad H(0)=0.
\]
Then $H(1)=1$, $H(s)=2H(s/2)$ for $0<s\leq1$, and $H$ is
not the identity. The function $H(s)/s$ has no limit at zero.
Define two candidate generators on $[0,1]$ by
\[
\psi_2(s)=1-\sqrt{s},\qquad \psi_1(s)=1-\sqrt{H(s)},
\]
and set both equal to zero for $s\geq1$.

To verify validity, for $0<s<1$ we have
\begin{align*}
H'(s)&=1+\epsilon\{\sin(\omega\log s)+\omega\cos(\omega\log s)\},\\
sH''(s)&=\epsilon\{\omega\cos(\omega\log s)-\omega^2\sin(\omega\log s)\}.
\end{align*}
Since $9<\omega<10$, $H'(s)\geq1-11\epsilon>0$ and
$|sH''(s)|\leq110\epsilon$. In particular
\[
2H(s)H''(s)\leq220(1+\epsilon)\epsilon
<(1-11\epsilon)^2\leq H'(s)^2.
\]
Thus $\sqrt{H(s)}$ is increasing and concave, and $\psi_1$
is decreasing and convex. The same properties hold for $\psi_2$.
Continuity at the endpoints and the upward jump to the zero
slope at one preserve convexity after extension. Both are therefore
valid bivariate Williamson generators; their radial laws have
essential upper endpoint one, since the generators vanish
precisely on $[1,\infty)$. For both generators
$(1-\psi_j(s))/s\to\infty$ at zero. The inverse-moment condition
fails (the difference quotient identity in the theorem proof
would otherwise give a finite limit).

Write $\eta_j=\psi_j^{-1}$, so $\eta_2=H\circ\eta_1$.
For $u\in[0,1]$, put $x=\eta_1(u)$. If $2x\leq1$, the
dyadic equation implies
\[
\mathcal C_1(u,u)=\psi_1(2x)
=\psi_2(H(2x))=\psi_2(2H(x))=\mathcal C_2(u,u).
\]
If $2x>1$, both diagonal values vanish, since $H$ is increasing
and $H(1/2)=1/2$. The copulas are nevertheless distinct: if
they agreed everywhere, then for any $x,y>0$ with $x+y<1$,
evaluation at $(\psi_1(x),\psi_1(y))$ would give
$H(x+y)=H(x)+H(y)$. Continuity would force $H$ to be linear,
contrary to its definition.

Now take the same known strictly increasing continuous margin
$F$ for both latent times and both models, for example a unit-rate
exponential distribution. Each copula is exchangeable and has
no mass on the diagonal. To see the latter, use the bivariate
radial-simplex representation: conditional on $R=r>0$,
$(U,V)=(\psi_j(rS),\psi_j(r(1-S)))$ with $S$ uniform on
$(0,1)$. Strict decrease on $[0,1]$ implies $U=V$ only
if $S=1/2$, a null event. Hence $T=C$ also has probability zero.
Exchangeability now gives
\[
\mathbb P_j(Y\in A,\Delta=1)=\mathbb P_j(Y\in A,\Delta=0)
=\tfrac12\mathbb P_j(Y\in A)
\]
for every Borel set $A$. The diagonal identity yields the same
$F_Y(t)=2F(t)-\mathcal C_j(F(t),F(t))$ for the two models under the
distribution convention. Under the survival convention it gives
\[
 \mathbb P(Y>t)=\mathcal C_j(1-F(t),1-F(t)),
\]
which again agrees in both models.
Their complete observable laws are identical despite distinct
copulas and identical known margins.

\paragraph{A consequence for stability of atomic estimation.}
The last example also exhibits a limitation of identification over
increasingly rich finite atomic classes. Let $R_j$ denote the two
radial laws and approximate each by
$R_{j,n}=\lceil nR_j\rceil/n$. These laws have finite support,
positive atoms after removing zero masses, and upper endpoint one.
Their generators converge pointwise to $\psi_j$ by dominated
convergence, and uniformly on $[0,1]$ by monotonicity and continuity
of the limits. Strict monotonicity of the limiting generators
implies uniform convergence of their inverses on $[0,1]$, hence
uniform convergence of the corresponding copulas. In particular,
the uniform distance between the two sequences of copulas tends
to the strictly positive distance between $\mathcal C_1$ and
$\mathcal C_2$.

With the same known continuous strictly increasing margins,
the observable distributions of both sequences converge weakly
to the same limit: the mapping from the latent pair to
$(Y,\Delta)$ is continuous off the tie set, which has probability
zero under both limiting laws. Thus exact population identification
at each finite atomic specification does not give uniform stability
of the inverse map in the weak topology over the union of these
classes. This observation does not by itself establish a likelihood
rate or explain any particular numerical failure.

\section{Maximum likelihood estimation}
\label{sec:fully-parametric-radial-estimation}

We now specialise to the finite atomic radial class for estimation,
using the distribution-copula convention throughout this section,
the simulations, and the application.
The observed-data likelihood is defined for continuous parametric
margins and a bivariate distribution copula, as in
\citet{czado2023dependent}.

\paragraph{Radial dependence parameter.}
Throughout this section, the number of radial atoms $K$ and the Williamson
order $d$ are treated as fixed. For the radial law defined in
\eqref{eq:finite-radial-law}, write $\vartheta$ for its free parameter. In these natural coordinates,
$r_K=1$ is fixed and $p_K=1-\sum_{k=1}^{K-1}p_k$; a convenient
vector of free radial parameters is
\begin{equation}
  \vartheta
  = (r_1,\ldots,r_{K-1},p_1,\ldots,p_{K-1})^{\mathsf T}
  \in \Theta_R,
  \label{eq:free-radial-parameter}
\end{equation}
where
\begin{equation}
  \Theta_R
  = \left\{
      \vartheta:
      0<r_1<\cdots<r_{K-1}<1,\quad
      p_k>0,\quad
      \sum_{k=1}^{K-1}p_k<1
    \right\}.
  \label{eq:radial-parameter-space}
\end{equation}
Thus, for fixed $K$, the radial component contains $2K-2$ free parameters.

Denote the corresponding generator in
\eqref{eq:finite-williamson-generator} by $\psi_\vartheta$, and its generalized
inverse by
\begin{equation}
  \eta_{\vartheta}(u)
  = \psi_{\vartheta}^{-1}(u)
  = \inf\{t\geq0:\psi_{\vartheta}(t)\leq u\},
  \qquad u\in[0,1].
  \label{eq:inverse-radial-generator-estimation}
\end{equation}
The right derivative of the generator, used for numerical evaluation, is
\begin{equation}
  \psi_{\vartheta,+}'(t)
  = -(d-1)
    \sum_{k:r_k>t}
      \frac{p_k}{r_k}
      \left(1-\frac{t}{r_k}\right)^{d-2}.
  \label{eq:radial-generator-derivative-estimation}
\end{equation}
This agrees with the ordinary derivative off the knots and equals zero
for $t\geq1$. For fixed parameters, each of $\eta_\vartheta(F_T(y))$,
$\eta_\vartheta(F_C(y))$ and their sum is strictly decreasing in $y>0$,
so each meets each knot at most once. As $Y$ is atomless, the choice
of density version at these times is immaterial almost surely for
each fixed parameter. It does not imply smoothness of the sample
criterion as parameters vary.

The associated Archimedean copula is
\begin{equation}
  \mathcal C_{\vartheta}(u,v)
  = \psi_{\vartheta}\!\left(
      \eta_{\vartheta}(u)+\eta_{\vartheta}(v)
    \right).
  \label{eq:radial-copula-estimation}
\end{equation}
Write $U=F_T(T)$ and $V=F_C(C)$. Where the derivatives exist,
the conditional distribution functions are
$h_{C\mid T,\vartheta}(v\mid u)=\partial_u\mathcal C_\vartheta(u,v)$
and $h_{T\mid C,\vartheta}(u\mid v)=\partial_v\mathcal C_\vartheta(u,v)$,
respectively. Their expressions in terms of the generator are
\begin{align}
  h_{C\mid T,\vartheta}(v\mid u)
  &= \frac{
       \psi_{\vartheta}'\!\left(
         \eta_{\vartheta}(u)+\eta_{\vartheta}(v)
       \right)
     }{
       \psi_{\vartheta}'\!\left(\eta_{\vartheta}(u)\right)
     },
  \label{eq:h-c-given-t-radial}\\
  h_{T\mid C,\vartheta}(u\mid v)
  &= \frac{
       \psi_{\vartheta}'\!\left(
         \eta_{\vartheta}(u)+\eta_{\vartheta}(v)
       \right)
     }{
       \psi_{\vartheta}'\!\left(\eta_{\vartheta}(v)\right)
     }.
  \label{eq:h-t-given-c-radial}
\end{align}
The formulas apply almost everywhere along the marginal curve; at
knots we use the right derivative for numerical evaluation.

The finite radial copula is singular for $d=2$: conditional on
$R=r_k$, $(\eta(U),\eta(V))$ lies on the line $x+z=r_k$.
Nevertheless $\mathbb P(T=C)=0$: the curve
$(\eta(F_T(t)),\eta(F_C(t)))$ meets each such line at most once,
and the conditional simplex coordinate has a continuous law.
For $d\geq3$, the first two simplex coordinates have a joint
density and the tie curve has two-dimensional Lebesgue measure
zero. The observed subdensities below are therefore valid also
in the singular case.

\paragraph{Observed-data likelihood.}
Let
\begin{equation*}
  \mathcal D_n=\{(Y_i,\Delta_i):i=1,\ldots,n\},
  \qquad
  Y_i=\min(T_i,C_i),
  \qquad
  \Delta_i=\mathbf 1(T_i\leq C_i),
\end{equation*}
be an i.i.d. sample from the observable distribution. Define the full
finite-dimensional parameter vector by
\begin{equation}
  \alpha
  = (\vartheta^{\mathsf T},
     \theta_T^{\mathsf T},
     \theta_C^{\mathsf T})^{\mathsf T}
  \in \mathcal A,
  \qquad
  \mathcal A=\Theta_R\times\Theta_T\times\Theta_C.
  \label{eq:full-radial-parameter}
\end{equation}
For an observed time $y$, write
\begin{equation*}
  u_{\theta_T}(y)=F_{T,\theta_T}(y),
  \qquad
  v_{\theta_C}(y)=F_{C,\theta_C}(y).
\end{equation*}
The two observable subdensities are
\begin{align}
  g_1(y;\alpha)
  &=f_{T,\theta_T}(y)
    \left[
      1-h_{C\mid T,\vartheta}\!\left(
        v_{\theta_C}(y)\mid u_{\theta_T}(y)
      \right)
    \right],
  \label{eq:event-subdensity-radial}\\
  g_0(y;\alpha)
  &=f_{C,\theta_C}(y)
    \left[
      1-h_{T\mid C,\vartheta}\!\left(
        u_{\theta_T}(y)\mid v_{\theta_C}(y)
      \right)
    \right].
  \label{eq:censoring-subdensity-radial}
\end{align}
Here, $g_1$ is the subdensity of an observed event and $g_0$ is the
subdensity of an observed censoring time. Hence, the density of the observable
pair $(Y,\Delta)$ can be written as
\begin{equation}
  f_{Y,\Delta,\alpha}(y,\delta)
  =g_1(y;\alpha)^{\delta}
   g_0(y;\alpha)^{1-\delta},
  \qquad \delta\in\{0,1\}.
  \label{eq:observed-density-radial}
\end{equation}

The corresponding log-likelihood (omitting unselected terms, with
$\log 0=-\infty$ for a selected zero subdensity) is
\begin{align}
  \ell_n(\alpha;\mathcal D_n)
  &=\sum_{i=1}^{n}
    \log f_{Y,\Delta,\alpha}(Y_i,\Delta_i)
    \notag\\
  &=\sum_{i=1}^{n}
    \left\{
      \Delta_i\log g_1(Y_i;\alpha)
      +(1-\Delta_i)\log g_0(Y_i;\alpha)
    \right\}.
  \label{eq:radial-observed-loglikelihood}
\end{align}

\paragraph{Maximum likelihood estimator.}
For fixed $K$ and $d$, a maximum likelihood estimator, when a maximiser
exists, is defined by
\begin{equation}
  \widehat{\alpha}_n
  = (\widehat{\vartheta}_n^{\mathsf T},
     \widehat{\theta}_{T,n}^{\mathsf T},
     \widehat{\theta}_{C,n}^{\mathsf T})^{\mathsf T}
  \in
  \underset{\alpha\in\mathcal A}{\operatorname{arg\,max}}
  \ \ell_n(\alpha;\mathcal D_n).
  \label{eq:radial-mle}
\end{equation}
The maximiser need not exist or be unique on the open parameter space.
The numerical studies use an approximate maximiser obtained by
multistart optimisation. The corresponding estimated radial law is
\begin{equation}
  \widehat{\mathcal L}(R)
  =\sum_{k=1}^{K}\widehat p_{k,n}\,
    \delta_{\widehat r_{k,n}},
  \qquad
  \widehat r_{K,n}=1,
  \qquad
  \widehat p_{K,n}
  =1-\sum_{k=1}^{K-1}\widehat p_{k,n}.
  \label{eq:estimated-radial-distribution}
\end{equation}

Its distribution function is
$\widehat F_{R,n}(r)=\sum_k\widehat p_{k,n}\mathbf 1_{\{\widehat r_{k,n}\leq r\}}$.
With positive masses and distinct locations, an incorrect number of
atoms excludes the true radial law from the fitted class. For too
many atoms the true law may nevertheless lie in its closure.
Under conditions for existence and consistency of extremum estimators,
a population target is a pseudo-true parameter
\begin{equation}
  \alpha^*
  \in \underset{\alpha\in\mathcal A}{\operatorname{arg\,max}}
  \;\mathbb E_0\!\left[
    \log f_{Y,\Delta,\alpha}(Y,\Delta)
  \right],
  \label{eq:pseudo-true-parameter}
\end{equation}
where the expectation is taken under the true observable distribution. This
target is not computed here. The supremum may not be attained in an
open over-specified class, and the expression provides no coordinatewise
matching across different radial dimensions.

If $q_T=\dim(\Theta_T)$ and $q_C=\dim(\Theta_C)$, the total number of
free parameters is
\begin{equation}
  q=2K-2+q_T+q_C.
  \label{eq:number-free-parameters-radial}
\end{equation}
In particular, with two log-normal margins, $q_T=q_C=2$ and
$q=2K+2$.

\paragraph{Unconstrained parametrisation for numerical optimisation.}
The constraints on the locations and masses can be imposed automatically by
using two softmax transformations. Let $a_1,\ldots,a_K\in\mathbb R$ with
$a_K=0$, and define
\begin{equation}
  \omega_k(a)
  =\frac{\exp(a_k)}{\sum_{j=1}^{K}\exp(a_j)},
  \qquad
  r_k(a)=\sum_{j=1}^{k}\omega_j(a),
  \qquad k=1,\ldots,K.
  \label{eq:location-softmax-radial}
\end{equation}
Then
$0<r_1(a)<\cdots<r_K(a)=1$. Similarly, let
$b_1,\ldots,b_K\in\mathbb R$ with $b_K=0$, and set
\begin{equation}
  p_k(b)
  =\frac{\exp(b_k)}{\sum_{j=1}^{K}\exp(b_j)},
  \qquad k=1,\ldots,K.
  \label{eq:weight-softmax-radial}
\end{equation}
This guarantees $p_k(b)>0$ and $\sum_{k=1}^{K}p_k(b)=1$. Positive marginal
scale parameters can be handled on the logarithmic scale. For example, for
log-normal margins one may optimise over
\begin{equation*}
  (a_1,\ldots,a_{K-1},
   b_1,\ldots,b_{K-1},
   \mu_T,\log\sigma_T,
   \mu_C,\log\sigma_C)
  \in\mathbb R^{2K+2}.
\end{equation*}

For theoretical arguments or improved numerical stability, it can also be
useful to work on a separated parameter space on which, for some small fixed
$\varepsilon>0$,
\begin{equation*}
  p_k\geq\varepsilon,
  \qquad
  r_1\geq\varepsilon,
  \qquad
  r_{k+1}-r_k\geq\varepsilon.
\end{equation*}
These optional restrictions prevent nearly empty or nearly coincident
atoms. They are not imposed in the reported fits.

\paragraph{Numerical evaluation of the likelihood.}
For a trial value of the unconstrained parameter vector, the log-likelihood can
be evaluated as follows.
\begin{enumerate}
  \item Recover the ordered locations $r_1,\ldots,r_K$ and the masses
        $p_1,\ldots,p_K$ from \eqref{eq:location-softmax-radial} and
        \eqref{eq:weight-softmax-radial}.
  \item For every observation, compute
        $u_i=F_{T,\theta_T}(Y_i)$ and
        $v_i=F_{C,\theta_C}(Y_i)$.
  \item Compute $x_i=\eta_{\vartheta}(u_i)$ and
        $z_i=\eta_{\vartheta}(v_i)$. Since
        $\psi_{\vartheta}(0)=1$, $\psi_{\vartheta}(1)=0$, and
        $\psi_{\vartheta}$ is piecewise polynomial on $[0,1]$, the
        implementation locates the appropriate interval from its breakpoints
        and uses the explicit inverse available for $d=2$ and $d=3$.
  \item Evaluate \eqref{eq:h-c-given-t-radial} and
        \eqref{eq:h-t-given-c-radial}, and then evaluate
        \eqref{eq:radial-observed-loglikelihood}.
  \item Optimise jointly over radial and marginal working parameters
        using multiple Nelder--Mead starts.
\end{enumerate}
An initial independence fit provides a
marginal anchor and a Laplace or sandwich covariance approximation
for marginal perturbations. Radial starts use discretisations of the
independence radial law $\mathrm{Gamma}(d,1)$ or coverage of the
observed marginal curve. Each start is optimised jointly, retaining
the initial point if its criterion is better than the optimiser output.

\section{Simulations}

We assess the finite-sample behaviour of the estimator under correct
specification and misspecification of the number of radial atoms. Functional
discrepancies are used throughout so that the same criteria remain meaningful
across models with different numbers of atoms.

\subsection{Simulation protocol}
\label{subsec:simulation_protocol}

The simulation study is organised in two stages. A bi-atomic sample-size
experiment and a tri-atomic specification experiment provide preliminary
checks under atomic radial laws. The main continuous-radial experiment then
investigates whether the atomic estimator can approximate a continuous radial
law.

For the atomic experiments, the generating radial laws are
\[
\begin{aligned}
R2:\quad
&r=(0.50,1.00),
&&p=(0.50,0.50),\\
R3:\quad
&r=(0.35,0.70,1.00),
&&p=(0.30,0.40,0.30).
\end{aligned}
\]
All scenarios use log-normal margins with
$(\mu_T,\sigma_T)=(0,0.5)$ and $(\mu_C,\sigma_C)=(0,0.7)$.
This common margin configuration is denoted by M0 in the scenario identifiers
and tables.
The bi-atomic sample-size experiment varies
$n\in\{250,500,1000,2000\}$ under R2 and M0 with
$K_{\mathrm{true}}=K_{\mathrm{fit}}=2$. The tri-atomic specification
experiment generates under R3 at $n=1000$ and fits
$K_{\mathrm{fit}}\in\{2,3,4\}$, thereby comparing under-specification,
correct specification, and over-specification. The Williamson order is $d=2$
for R2 and $d=3$ for R3. We generate a uniform simplex vector
$\bm S$ independently of $R$, retain $U=\psi(RS_1)$ and
$V=\psi(RS_2)$, and set $T=F_T^{-1}(U)$ and $C=F_C^{-1}(V)$
before recording $(Y,\Delta)$. The continuous-radial experiment
uses the same sampling construction.

The continuous-radial experiment generates a $\mathrm{Beta}(2,2)$ radial law
with $d=2$ and
$n=1000$, then fits atomic models with $K_{\mathrm{fit}}\in\{5,10,20,30\}$ over
$M=100$ replications.

Data generation and optimisation use separate reproducible random-number
streams. All configurations use $M=100$ replications and 100 joint
Nelder--Mead starts per fitted model, with at most 5000 iterations
per start. The common optimisation and selection procedure is
described in Section~\ref{sec:fully-parametric-radial-estimation}.

In the continuous-radial experiment the same simulated sample is reused
for $K=5,10,20,30$ within each replication. At $K=5$ we use 100
independent starts. For $K=10,20,30$, 25 starts progressively embed the
selected fit at the preceding $K$ and 75 are diversified starts. Other
simulation configurations have no progressive warm starts.

For a loss $D$, the mean and Monte Carlo standard error across the $M$
replications are
\[
 \overline D=\frac{1}{M}\sum_{m=1}^{M}D_m,
 \qquad
 \operatorname{MCSE}(\overline D)
 =\frac{\operatorname{SD}(D_1,\ldots,D_M)}{\sqrt M}.
\]
\subsection{Functional comparisons and dependence summaries}

For graphical comparisons, let $c_\psi=\eta(1/2)$ and define
$R^\circ=R/c_\psi$, $\psi^\circ(t)=\psi(c_\psi t)$ and
$F_{R^\circ}(r)=F_R(c_\psi r)$. Then $\psi^\circ(1)=1/2$.
Each plotted law uses its own half-generator scale. The scale-adjusted
losses in Appendix~\ref{app:performance_criteria} minimise over relative
scales and use the true half-generator scale to set the units.

The radial, generator, copula, and marginal losses used below are defined in
Appendix~\ref{app:performance_criteria}. Functional losses are preferred to
coordinatewise atomic errors because they remain meaningful when
$K_{\mathrm{fit}}\neq K_{\mathrm{true}}$.

For $(U,V)\sim\mathcal C$, define the bivariate Kendall distribution
$K_{\mathcal C}(u)=\mathbb P\{\mathcal C(U,V)\leq u\}$ and the
non-positive dependence function
\begin{equation}
\lambda_{\mathcal C}(u)=u-K_{\mathcal C}(u)
=\eta(u)\psi'_-\{\eta(u)\},\qquad 0<u<1,
\label{eq:kendall-lambda}
\end{equation}
where $\psi'_-$ is the left derivative. The scalar Kendall
concordance coefficient is
$\tau_{\mathcal C}=1+4\int_0^1\lambda_{\mathcal C}(u)\,du$.
The notation $K_{\mathcal C}$ is distinct from the number $K$ of atoms.
Appendix~\ref{app:kendall-conventions} gives the radial representation
and numerical conventions at jumps.

\subsection{Preliminary checks}
\label{subsec:simulation_results}

Before considering a continuous radial law, we perform two targeted checks
under atomic data-generating models. The bi-atomic experiment examines the
effect of sample size, while the tri-atomic experiment examines
misspecification of the fitted number of atoms.

\subsubsection{Experiment A: effect of sample size}
\label{subsubsec:sample_size_results}

Experiment A compare estimation errors for a model with only two radial atoms, at sample sizes 250, 500, 1000 and 2000, with all other settings held fixed.

\begin{figure}[H]
    \centering
    \includegraphics[width=0.95\textwidth]{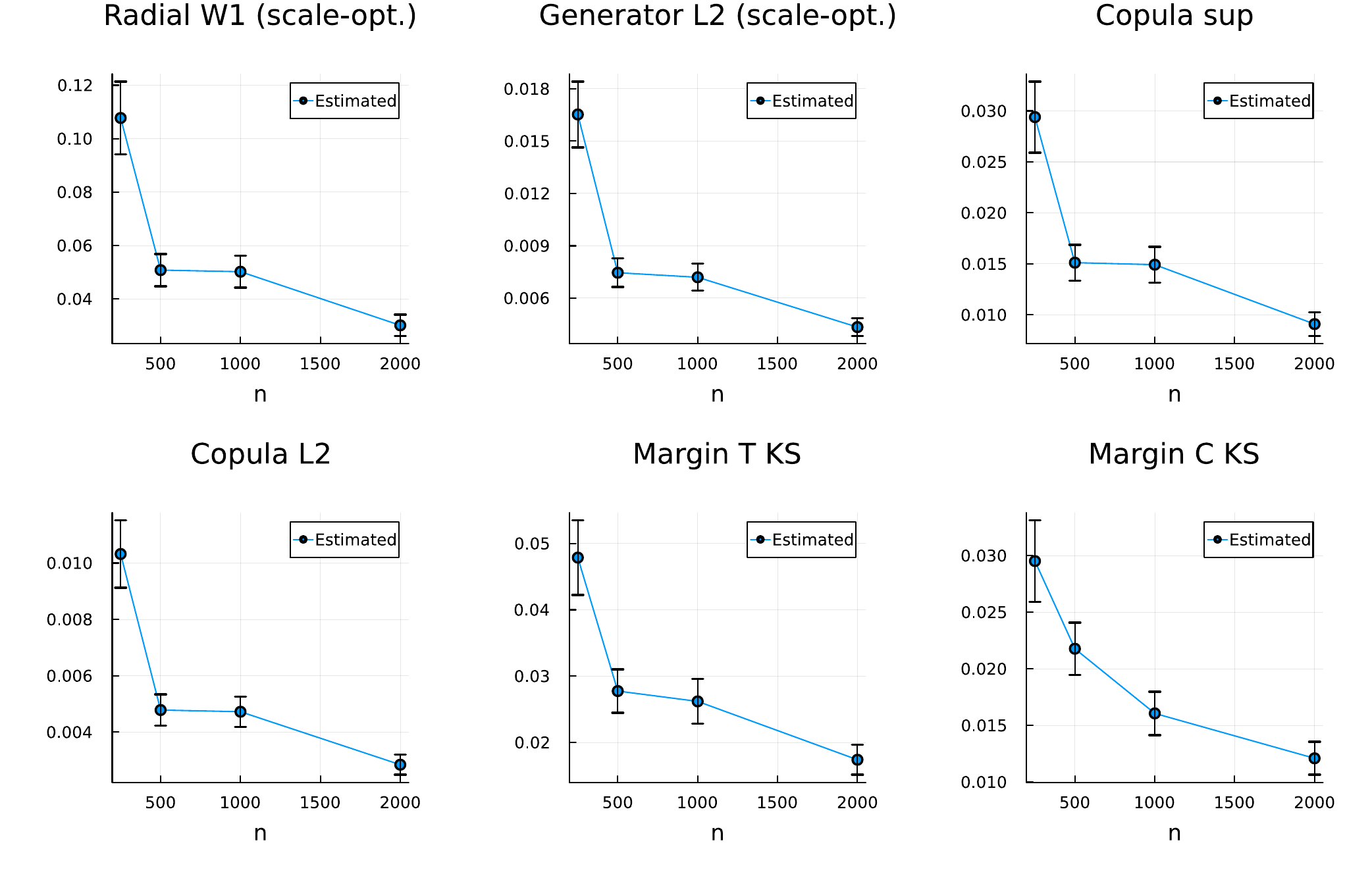}
    \caption{Estimation errors as functions of sample size in the bi-atomic
    sample-size experiment.
    The data-generating configuration is held fixed while
    $n$ varies over $\{250,500,1000,2000\}$. The panels display the
    scale-adjusted radial Wasserstein distance, scale-adjusted generator $L^2$ distance, uniform and $L^2$
    copula distances, and Kolmogorov--Smirnov distances for the event-time
    ($T$) and censoring ($C$) marginal distributions. Points represent Monte
Carlo mean errors and error bars represent $\pm 1.96$ Monte Carlo standard
errors (MCSEs).}
    \label{fig:errors_by_n}
\end{figure}

The graphical analysis uses six functional error measures:
the scale-adjusted Wasserstein-$1$ distance between the true and estimated radial
distributions, the scale-adjusted $L^2$ distance between the true and estimated
Archimedean generators, the uniform distance between the true and
estimated copulas, the $L^2$ distance between the copulas, and the
Kolmogorov--Smirnov distances for the two fitted margins. The latter two
criteria are essential measures of overall fit quality: accurate recovery of
the dependence structure would not compensate for poorly estimated event-time
or censoring distributions. 
Figure~\ref{fig:errors_by_n} shows summaries of these six criteria on separate scales. Their numerical values and MCSEs are reported in Appendix~\ref{app:detailed_simulation_tables}.

All six mean losses decrease between $n=250$ and $n=2000$.
For example, the scale-adjusted radial Wasserstein loss falls from
0.1077 to 0.0301 and the uniform copula loss from 0.0294 to 0.0091.
Small differences between intermediate sample sizes should be read
relative to their Monte Carlo standard errors.

\subsubsection{Experiment B: misspecification of the number of radial atoms}

\label{subsubsec:misspecification_results}

Experiment B investigates the sensitivity of the estimation
procedure to misspecification of the number of radial atoms. In the
tri-atomic specification experiment,
the true radial distribution contains
\(
    K_{\mathrm{true}} = 3
\)
atoms, while the fitted model uses
\(
    K_{\mathrm{fit}} \in \{2,3,4\}.
\)
These three cases correspond, respectively, to under-specification,
correct specification, and over-specification. Since models with
different numbers of atoms do not admit a natural coordinatewise
matching of their atomic parameters, the comparison is based exclusively
on functional discrepancies that remain well defined across the three
fitted dimensions. In particular, coordinatewise biases and RMSEs of
the individual atom locations and masses are not interpreted when
$K_{\mathrm{fit}}\neq K_{\mathrm{true}}$.

\begin{figure}[H]
    \centering
    \includegraphics[width=0.90\textwidth]{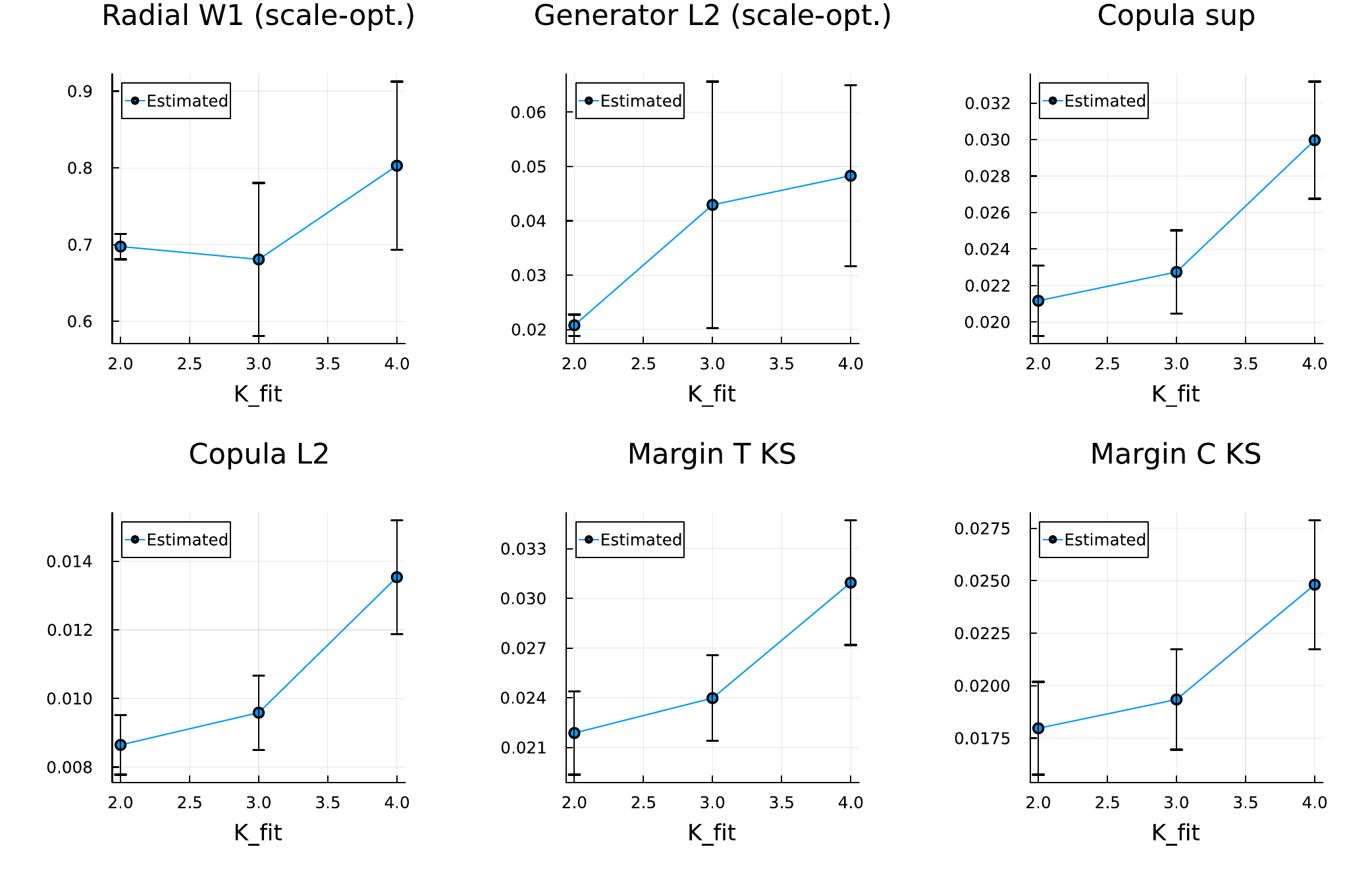}
    \caption{Functional estimation errors for under-specification,
    correct specification, and over-specification of the number of
    radial atoms in the tri-atomic specification experiment. The true radial distribution contains
    $K_{\mathrm{true}}=3$ atoms, while
    $K_{\mathrm{fit}}\in\{2,3,4\}$. The comparison is based on
    scale-adjusted radial Wasserstein, scale-adjusted generator $L^2$, uniform and $L^2$ copula, and both
    marginal Kolmogorov--Smirnov distances. It uses functional discrepancies rather than coordinatewise atomic
    parameter errors, since the latter are not directly comparable
    across models of different dimensions.}
    \label{fig:K_specification}
\end{figure}

Figure~\ref{fig:K_specification} provides a graphical comparison of the
same six functional errors across the three fitted values of $K$.

The mean uniform copula loss is 0.0212, 0.0227 and 0.0300 for
$K_{\mathrm{fit}}=2,3,4$, respectively. Correct specification does
not uniformly minimise the finite-sample losses: the mean radial
loss is lowest at $K=3$, whereas mean generator, copula and marginal
losses are lowest at $K=2$. These comparisons include optimisation
variability; small differences should be read relative to their MCSEs.

\newcommand{\mainexperimentresults}{%
\subsection{Experiment C: continuous radial distribution}
\label{subsubsec:continuous_results}

The continuous-radial experiment investigates the approximation of a
$\mathrm{Beta}(2,2)$ radial distribution by finite discrete radial
distributions. Unlike the previous experiments, the true radial
distribution is continuous, so that $K_{\mathrm{true}}$ is not defined.
We consider

\[
    K_{\mathrm{fit}} \in \{5,10,20,30\},
\]

with sample size $n=1000$ and $M=100$ Monte Carlo replications for each
configuration.

The corresponding numerical values are reported in
Appendix~\ref{app:detailed_simulation_tables}.

Figure~\ref{fig:continuous_radial} complements the numerical summary by
showing how the same six functional estimation errors evolve as the number of
fitted atoms increases.

\begin{figure}[H]
    \centering
    \includegraphics[width=0.90\textwidth]{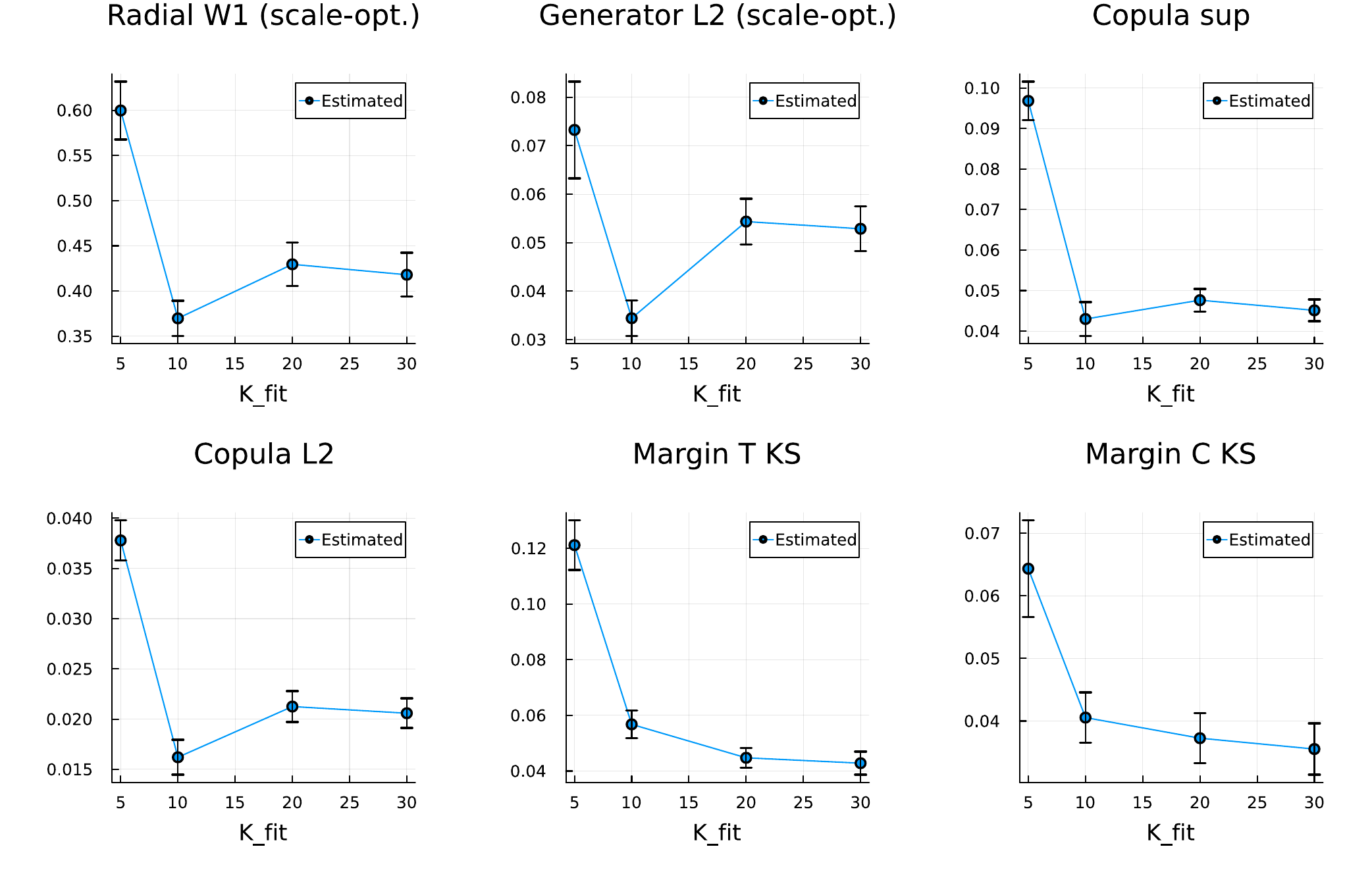}
    \caption{Functional estimation errors for the approximation of the
    continuous $\mathrm{Beta}(2,2)$ radial distribution. The six panels show
    the scale-adjusted radial Wasserstein distance, scale-adjusted generator $L^2$ distance, uniform and
    $L^2$ copula distances, and the two marginal Kolmogorov--Smirnov distances.
    Curves describe Monte Carlo mean errors and bars represent $\pm 1.96$
    MCSEs. The sample
    size is fixed at $n=1000$ and the comparison uses
    $K_{\mathrm{fit}}\in\{5,10,20,30\}$.}
    \label{fig:continuous_radial}
\end{figure}

To assess the criterion actually optimized by the estimator,
Figure~\ref{fig:C_training_likelihood} shows the observed-data
negative log-likelihood of the fitted continuous-radial approximation
for $K=5,10,20,30$, alongside the corresponding improvement over an
independence model fitted to the \emph{same} simulated sample.
Bars represent $1.96$ Monte Carlo standard errors. The training
likelihood is in-sample and does not measure approximation error,
nor can its raw values establish monotonicity of predictive quality.
The same Monte Carlo sample is used for all four fitted values of $K$
within a replication, so comparisons can also be made pairwise.

\begin{figure}[H]
    \centering
    \includegraphics[width=0.93\textwidth]{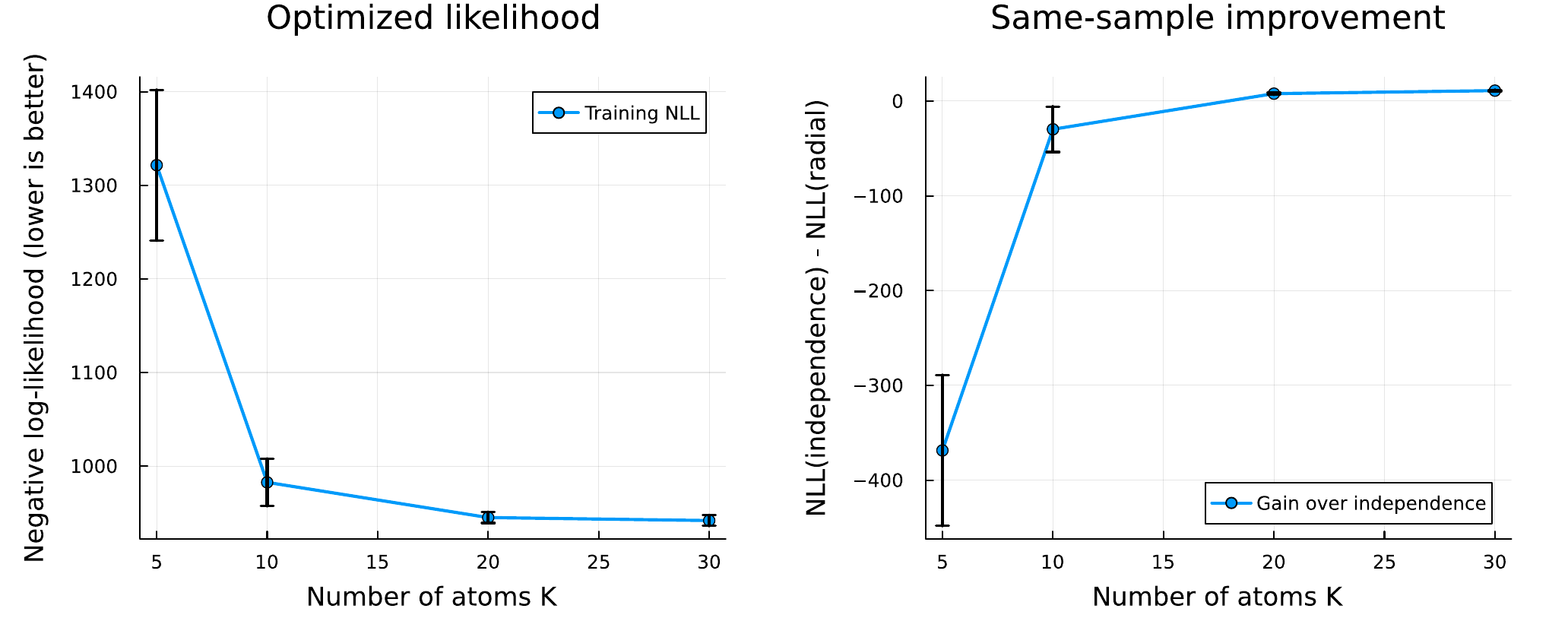}
    \caption{Continuous radial experiment (C): mean optimized
    training negative log-likelihood (left; smaller is better) and
    gain over the independently fitted margins on the same sample
    (right; larger is better), for $K\in\{5,10,20,30\}$.
    Error bars are $1.96$ Monte Carlo standard errors.}
    \label{fig:C_training_likelihood}
\end{figure}

The marginal panels are central to this comparison. Increasing $K$ is useful
only if the added flexibility improves the dependence approximation without
destabilizing estimation of either the event-time or censoring margin.

The main continuous-radial experiment is also examined directly at the
functional level. Figure~\ref{fig:continuous_radial_reconstruction} compares
the true radial distribution function with the mean estimated distribution
for each fitted number of atoms. The envelopes describe pointwise Monte Carlo
variability and are not confidence bands.

\begin{figure}[H]
    \centering
    \includegraphics[width=0.98\textwidth]{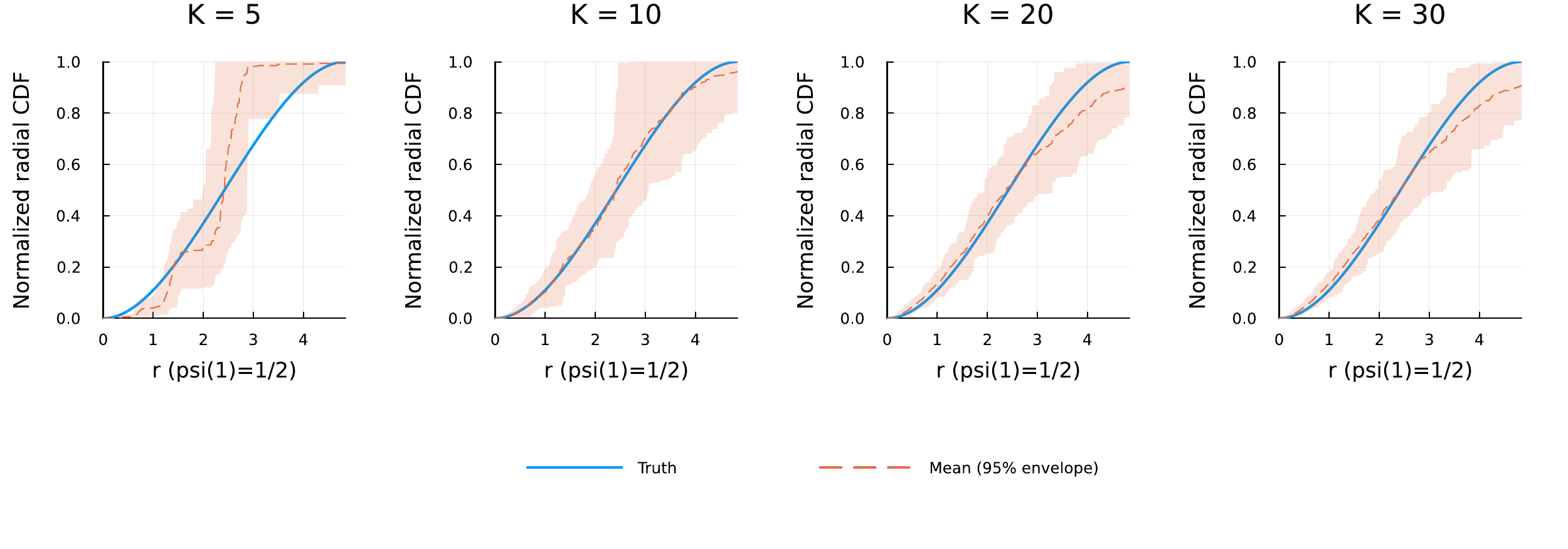}
    \caption{Reconstruction of the continuous $\mathrm{Beta}(2,2)$ radial
    distribution for $K\in\{5,10,20,30\}$. The solid curve is the true CDF, the
    dashed curve is the mean estimated CDF, and the shaded region is the
    pointwise central $95\%$ Monte Carlo envelope over all saved fits.}
    \label{fig:continuous_radial_reconstruction}
\end{figure}

Figure~\ref{fig:continuous_generator_reconstruction} gives the corresponding
comparison for the Williamson generator. In the present bivariate experiment,
the $\mathrm{Beta}(2,2)$ radial law induces the order-two generator
$\psi_0(t)=(1-t)_+^3$, with $\mathbb E(R^{-1})=3$. The simulation uses
this generator for the distribution copula, whereas
\cref{thm:distribution-id} establishes identification for this convention.
The radial and generator
curves use the half-generator normalisation
$\psi_0^\circ(t)=\psi_0(c_\psi t)$, with $c_\psi=1-2^{-1/3}$;
each fitted law uses its own half-generator scale.

\begin{figure}[H]
    \centering
    \includegraphics[width=0.98\textwidth]{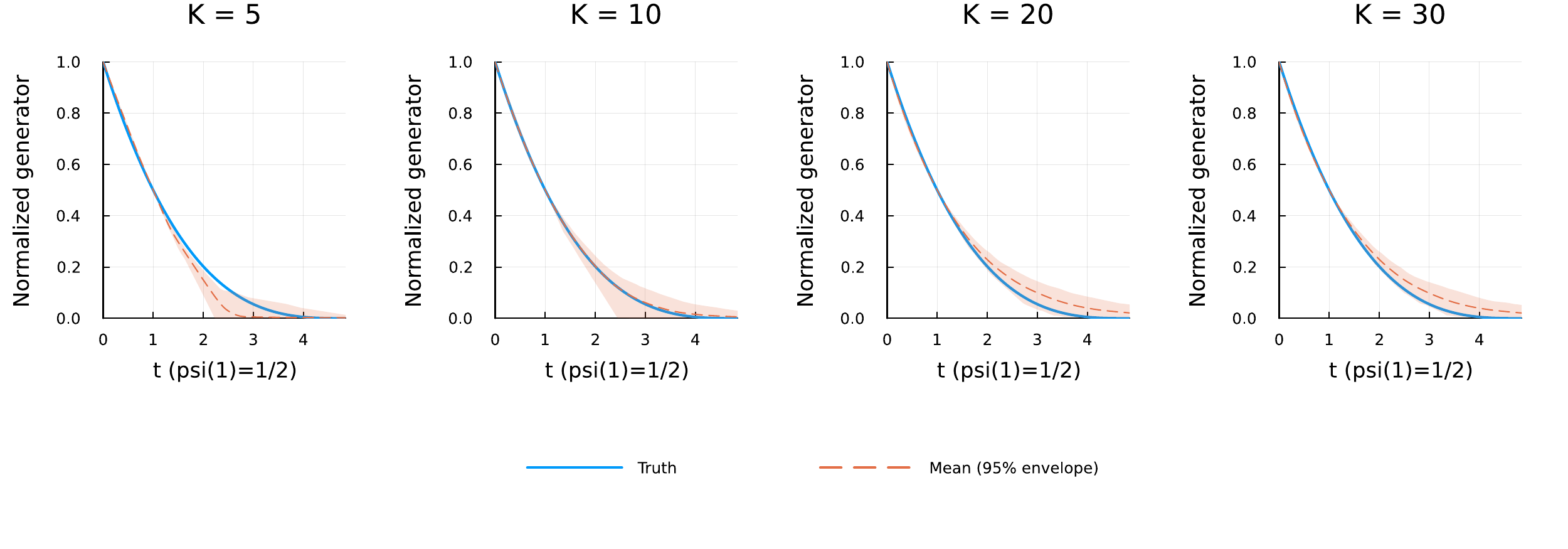}
    \caption{True and estimated Williamson generators in the continuous-radial
    experiment. The dashed curves are Monte Carlo mean estimates and the
    shaded regions are pointwise $95\%$ Monte Carlo envelopes.}
    \label{fig:continuous_generator_reconstruction}
\end{figure}

Finally, Figure~\ref{fig:continuous_kendall_lambda} compares the function
$\lambda_{\mathcal C}$ from \eqref{eq:kendall-lambda} across the four
fitted models, using the stated numerical convention at knots.

\begin{figure}[H]
    \centering
    \includegraphics[width=0.98\textwidth]{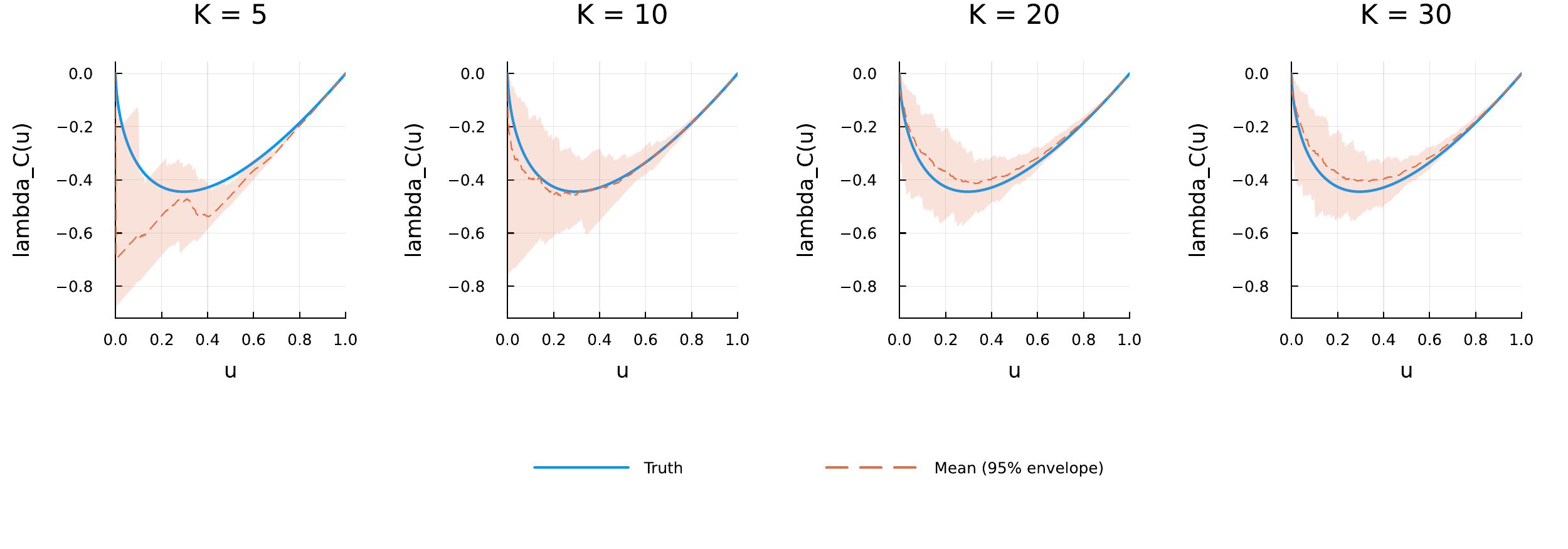}
    \caption{True and estimated dependence functions
    $\lambda_{\mathcal C}(u)=u-K_{\mathcal C}(u)$ for
    $K\in\{5,10,20,30\}$. The dashed curves are Monte Carlo mean estimates and
    the shaded regions are pointwise $95\%$ Monte Carlo envelopes.}
    \label{fig:continuous_kendall_lambda}
\end{figure}

The mean radial, generator and copula losses are lowest at $K=10$,
whereas both marginal losses continue to decrease through $K=30$.
In particular, the uniform copula loss drops from 0.0968 at $K=5$
to 0.0430 at $K=10$, but does not decrease further at larger $K$.
The results separate in-sample likelihood, radial and copula
recovery, and marginal recovery; they do not establish monotone
or asymptotic convergence with $K$.

}

\subsubsection{Functional reconstruction under correct specification}
\label{subsubsec:functional_reconstruction}

In addition to the scalar error measures reported in the preceding
experiments, the quality of the functional reconstruction is examined
directly for a representative correctly specified configuration. The
reference scenario uses the R3 radial distribution with
\[
    K_{\mathrm{true}} = K_{\mathrm{fit}} = 3,
    \qquad
    n = 1000,
\]
and uses all 100 saved Monte Carlo fits for this scenario.

\begin{figure}[H]
    \centering
    \includegraphics[width=0.82\textwidth]{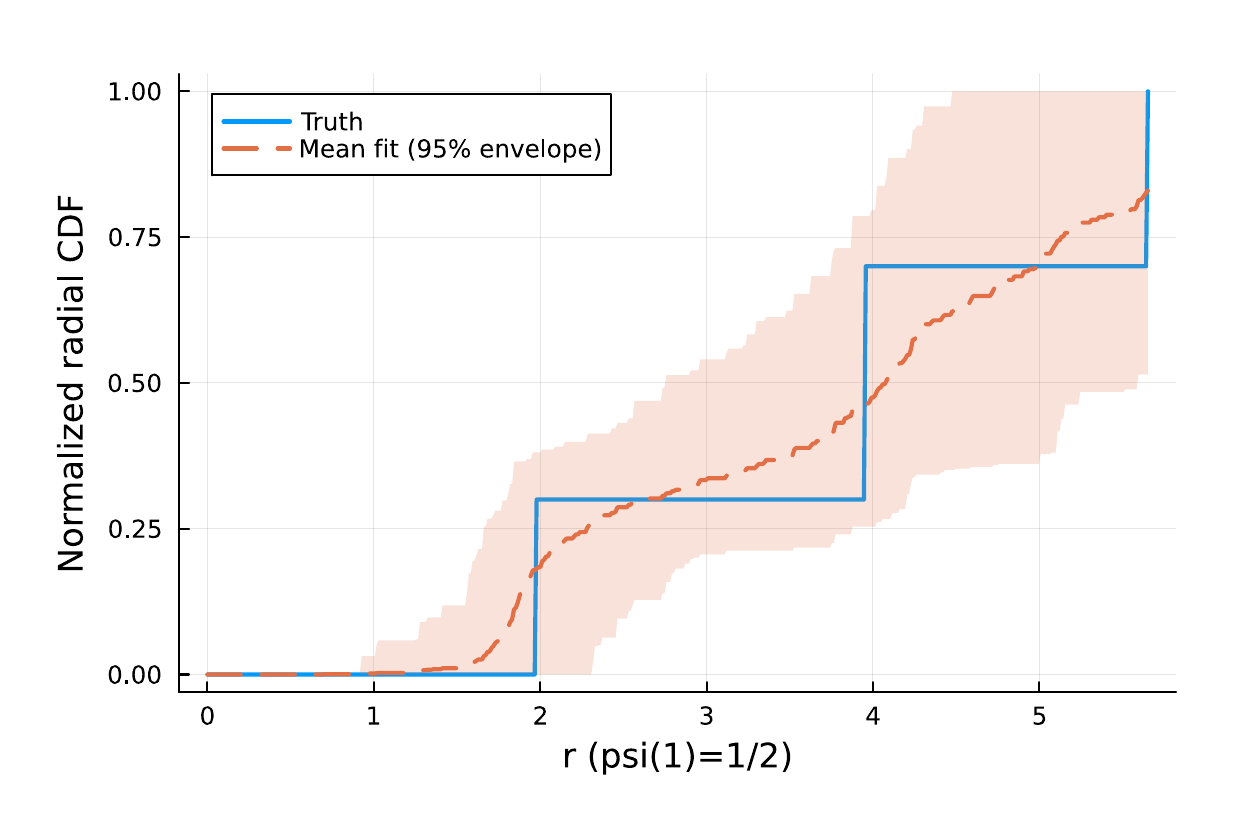}
    \caption{True radial distribution function and its mean estimate for the
    correctly specified R3 configuration with
    $K_{\mathrm{true}}=K_{\mathrm{fit}}=3$ and $n=1000$. The shaded region is
    the pointwise $95\%$ Monte Carlo envelope over all 100 saved fits.}
    \label{fig:true_estimated_radial}
\end{figure}

Figure~\ref{fig:true_estimated_radial} shows substantial variability in
the estimated radial CDF. The fitted jump locations vary across samples,
so averaging the discrete CDFs smooths the jumps of the true law.
The figure does not separate sampling variability, bias and optimisation
error in the fitted atomic parameters.

\paragraph{Generator and Kendall dependence function.}

\begin{figure}[H]
    \centering
    \includegraphics[width=0.98\textwidth]{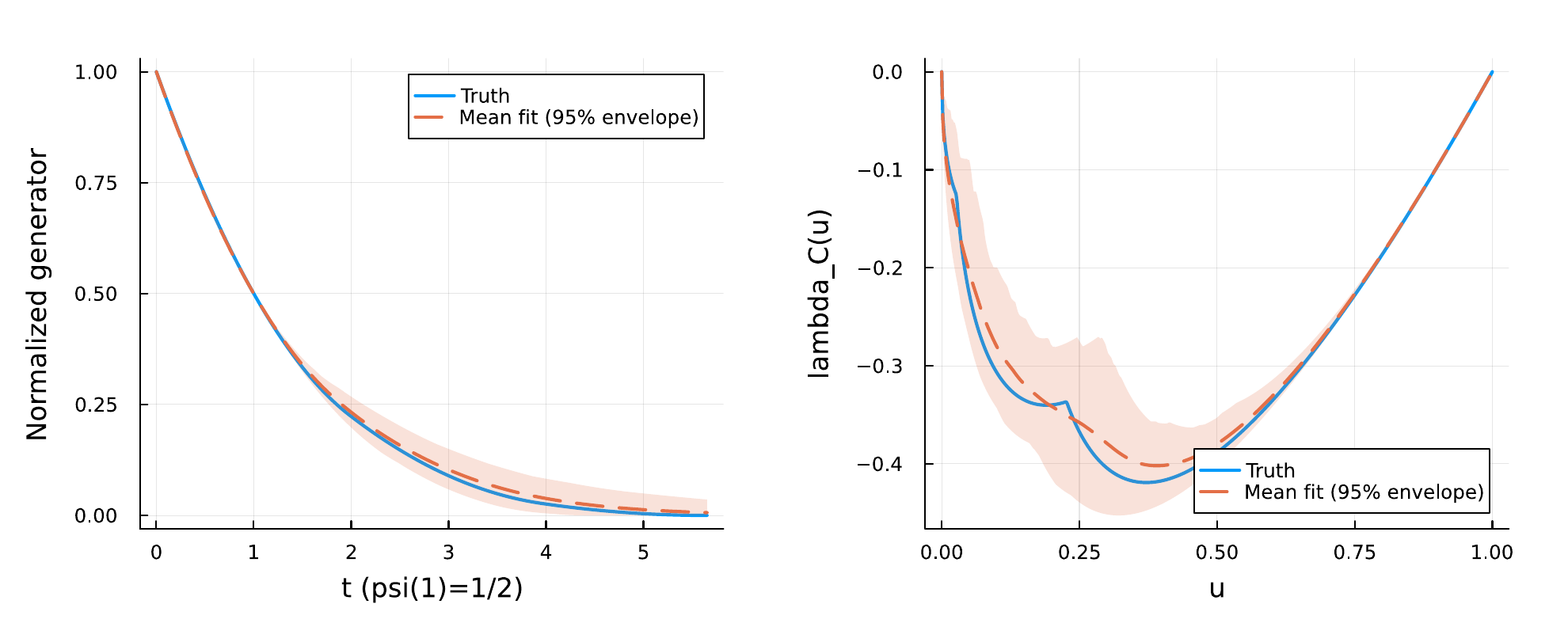}
    \caption{True and estimated Archimedean generator (left) and Kendall
    dependence function $\lambda_{\mathcal C}(u)=u-K_{\mathcal C}(u)$ (right)
    for the correctly
    specified R3 configuration with
    $K_{\mathrm{true}}=K_{\mathrm{fit}}=3$ and $n=1000$.
    In each panel, the solid line represents the true function, the dashed line
    the mean estimated function over all 100 saved fits, and the shaded region the
    pointwise $95\%$ Monte Carlo envelope of the estimated functions.}
    \label{fig:true_estimated_generator}
\end{figure}

Figure~\ref{fig:true_estimated_generator} provides the corresponding
comparison at the level of the Archimedean generator and of the
Kendall dependence function $\lambda_{\mathcal C}$ in \eqref{eq:kendall-lambda}. The true functions are compared
with their Monte Carlo mean estimates, together with pointwise $95\%$ Monte
Carlo envelopes.

The mean estimated generator is close to the truth over most of the
domain, although the envelope shows appreciable variability in its
central part. In this R3 scenario, variability in the latent radial
CDF thus coexists with a closer reconstruction of the generator.

\mainexperimentresults

\section{SEER pancreatic cancer application}
\label{sec:application}

\subsection{Data and fitted models}

We complement the simulation study with a real-data application based on the
pancreatic cancer example of \citet{czado2023dependent}. We construct an
updated cohort from the SEER Research Data, 17 Registries, November 2025
submission,\footnote{\url{https://seer.cancer.gov/data-software/}} restricting
attention to Black patients diagnosed with localised pancreatic cancer during
2004--2020. Observations with zero or unknown survival time and observations
with missing or unknown cause of death are excluded. We set $\Delta=1$ for
deaths attributed to pancreatic cancer and $\Delta=0$ for patients alive at
last follow-up or recorded as having died from another cause. The resulting
sample contains $n=2245$ observations, with 1257 events and 988 censored
observations. The median observed follow-up is 17 months; the corresponding
medians are 8 months among events and 63 months among censored observations.

As already noted in \cite{czado2023dependent}, treating deaths from other causes as censoring makes dependent censoring
plausible in this setting, since health status and risk factors can affect both
pancreatic cancer survival and mortality from competing causes.

We fit two fully parametric marginal specifications: log-normal margins for
both $T$ and $C$ (LN/LN) and Weibull margins for both variables (W/W).
Dependence is modelled by independence, Clayton, Frank, Gumbel, Gaussian, or
the finite-radial Archimedean model. For the latter, we examine Williamson
orders $d\in\{2,3\}$ and
$K\in\{2,3,5,10,20,30\}$. The main-text comparison reports $d=3$ with
$K\in\{10,20,30\}$, while the complete fitted grid is given in
Appendix~\ref{app:application_full_table}. The marginal and dependence
parameters are estimated jointly using the multistart optimisation
and candidate-selection procedure described in
Section~\ref{sec:fully-parametric-radial-estimation}. The likelihood
treats the recorded survival times in months as continuous observations;
it does not explicitly model rounding or separate administrative
censoring from death due to other causes.

Because the candidate models have different dimensions, the log-likelihood
at the retained fit is reported together with
\[
    \mathrm{AIC}=-2\ell+2q,
    \qquad
    \mathrm{BIC}=-2\ell+q\log n,
\]
where $q$ is the number of fitted continuous parameters. For a finite-radial
model with fixed $d$, $q=2K+2$; the Williamson order is treated as a structural
model index rather than an additional continuous parameter. The information
criteria are used descriptively: their regular-model asymptotic justifications
do not follow from the identification theorem, especially for singular or
nonregular atomic models.

\subsection{Model comparison}

Table~\ref{tab:application_main} gives the main comparison. Under LN/LN
margins, the radial fit with $K=30$ attains the largest log-likelihood, whereas
$K=30$ has the smallest AIC and Frank has the smallest BIC. Relative to Frank,
the $K=20$ radial model improves the log-likelihood by about $47.4$ units
and reduces AIC by about $20.8$, while its larger parameter count is sufficiently
penalised for BIC to prefer Frank. Increasing from $K=20$ to $K=30$ gains
about $47.2$ additional log-likelihood units for 20 extra parameters. Thus the
application displays a clear flexibility--parsimony trade-off rather than a
single criterion-independent winner.

\begin{table}[H]
\centering
\caption{Main SEER model comparison. For each marginal specification, bold
entries identify the largest log-likelihood and the smallest AIC and BIC.
The finite-radial rows shown here use Williamson order $d=3$; the complete
$d$--$K$ grid is reported in Appendix~\ref{app:application_full_table}.}
\label{tab:application_main}
\resizebox{\textwidth}{!}{%
\begin{tabular}{llrrrrrrr}
\toprule
Margins & Model & $d$ & $K$ & $q$ & log-lik. & AIC & BIC & $\tau$ \\
\midrule
LN/LN & Independence & -- & -- & 4 & -11642.25 & 23292.51 & 23315.38 & 0.0 \\
LN/LN & Clayton & -- & -- & 5 & -11634.39 & 23278.78 & 23307.37 & 0.097 \\
LN/LN & Frank & -- & -- & 5 & -11353.06 & 22716.13 & \textbf{22744.71} & 0.837 \\
LN/LN & Gumbel & -- & -- & 5 & -11390.69 & 22791.39 & 22819.97 & 0.874 \\
LN/LN & Gaussian & -- & -- & 5 & -11495.72 & 23001.44 & 23030.03 & 0.992 \\
LN/LN & Finite radial & 3 & 10 & 22 & -11334.47 & 22712.93 & 22838.69 & 0.691 \\
LN/LN & Finite radial & 3 & 20 & 42 & -11305.66 & 22695.32 & 22935.41 & 0.833 \\
LN/LN & Finite radial & 3 & 30 & 62 & \textbf{-11258.51} & \textbf{22641.02} & 22995.44 & 0.838 \\
\midrule
W/W & Independence & -- & -- & 4 & -11582.26 & 23172.51 & 23195.38 & 0.0 \\
W/W & Clayton & -- & -- & 5 & -11579.74 & 23169.48 & 23198.06 & 0.09 \\
W/W & Frank & -- & -- & 5 & \textbf{-11371.03} & \textbf{22752.07} & \textbf{22780.65} & 1.0 \\
W/W & Gumbel & -- & -- & 5 & -11416.58 & 22843.16 & 22871.74 & 0.891 \\
W/W & Gaussian & -- & -- & 5 & -11418.01 & 22846.02 & 22874.61 & 1.0 \\
W/W & Finite radial & 3 & 10 & 22 & -11435.35 & 22914.7 & 23040.46 & 0.511 \\
W/W & Finite radial & 3 & 20 & 42 & -11418.84 & 22921.67 & 23161.76 & 0.485 \\
W/W & Finite radial & 3 & 30 & 62 & -11412.65 & 22949.29 & 23303.71 & 0.556 \\
\bottomrule
\end{tabular}
}
\end{table}

The dependence estimates show that the likelihood gain is not simply explained
by a larger scalar concordance coefficient. Under LN/LN margins, Frank,
radial $K=20$, and radial $K=30$ have Kendall's
$\tau$ equal to approximately $0.837$, $0.833$, and $0.838$, respectively,
despite the large differences in attained likelihood. This points instead to
differences in the \emph{shape} of the fitted dependence.

The W/W specification gives a qualitatively different picture. Frank has the
largest likelihood and the smallest AIC and BIC among the displayed models.
Moreover, the fitted Frank and Gaussian copulas are driven to essentially
perfect concordance, with $\tau$ rounding to one. We therefore use LN/LN as
the primary specification for graphical interpretation and regard W/W as a
margin-sensitivity analysis. The contrast also shows that added flexibility in
the copula does not make the marginal assumptions irrelevant.

\subsection{Fit to the observable censored-data distribution}

\begin{figure}[H]
    \centering
    \includegraphics[width=0.98\textwidth]{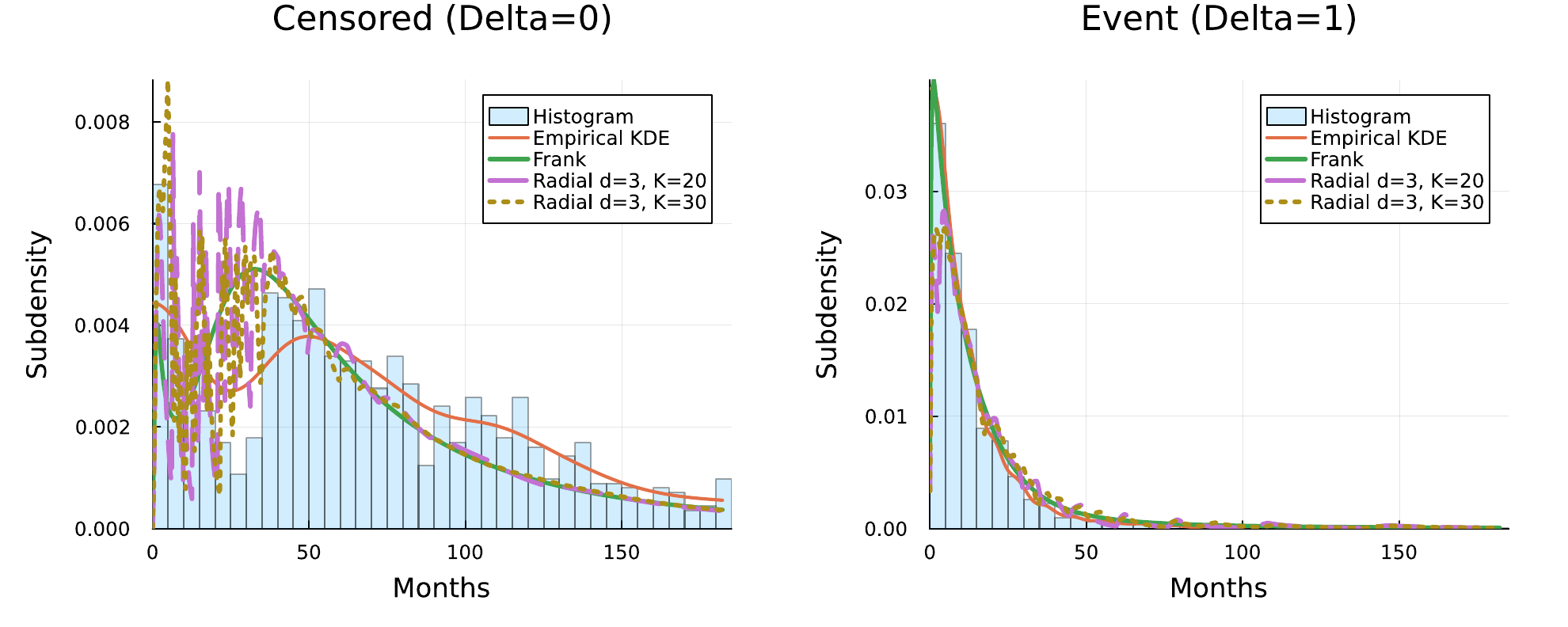}
    \caption{Observed-data fit under LN/LN margins. The left and right panels
    show the subdensities for censored observations ($\Delta=0$) and events
    ($\Delta=1$), respectively. Histograms and boundary-corrected empirical
    kernel density estimates are compared with the fitted Frank copula and the
    finite-radial models with $d=3$ and $K=20,30$.}
    \label{fig:application_subdensity}
\end{figure}

A direct assessment of fit is available at the level of the observed pair
$(Y,\Delta)$. Figure~\ref{fig:application_subdensity} compares the fitted
subdensities
\[
    f_{Y,\Delta}(y,0)
    \qquad\text{and}\qquad
    f_{Y,\Delta}(y,1)
\]
with empirical histograms and boundary-corrected kernel density estimates.
The histograms are normalised by the full sample size, so that on the full
range their areas reproduce the empirical proportions of censored and event
observations. Unlike the
latent marginal distributions of $T$ and $C$, these subdensities correspond
directly to observable-data quantities entering the likelihood.

The empirical distributions differ strongly between the two censoring states:
censored observations extend to substantially longer follow-up than events.
All three displayed models reproduce this broad contrast, while the radial
fits have enough additional dependence flexibility to adjust the observable
subdensity shape beyond the single-parameter Frank specification. This
observable-data comparison complements the information-criterion results and
avoids interpreting improved likelihood solely through latent quantities.

\subsection{Dependence shape and fitted margins}

\begin{figure}[H]
    \centering
    \includegraphics[width=0.78\textwidth]{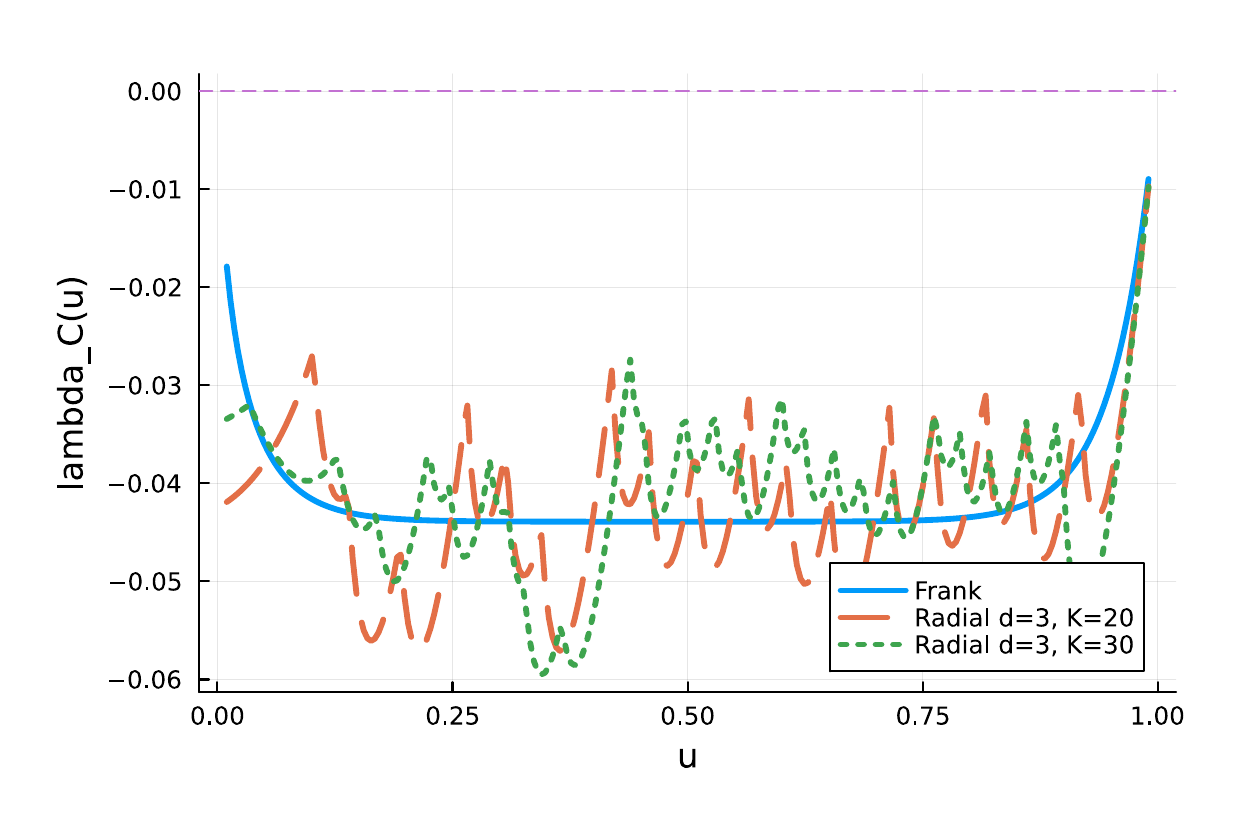}
    \caption{Fitted Kendall dependence functions under LN/LN margins for the
    Frank copula and finite-radial models with $d=3$ and $K=20,30$.}
    \label{fig:application_lambda}
\end{figure}

To make the dependence comparison explicit, Figure~\ref{fig:application_lambda}
plots the Kendall dependence function
$\lambda_{\mathcal C}(u)=u-K_{\mathcal C}(u)$ for Frank and the two radial
fits. The three models have similar global Kendall's $\tau$, but their
$\lambda_{\mathcal C}$ curves differ visibly over the unit interval. The
likelihood improvement of the radial models thus coexists with nearly
unchanged scalar concordance and a different fitted dependence shape.

\begin{figure}[H]
    \centering
    \includegraphics[width=0.98\textwidth]{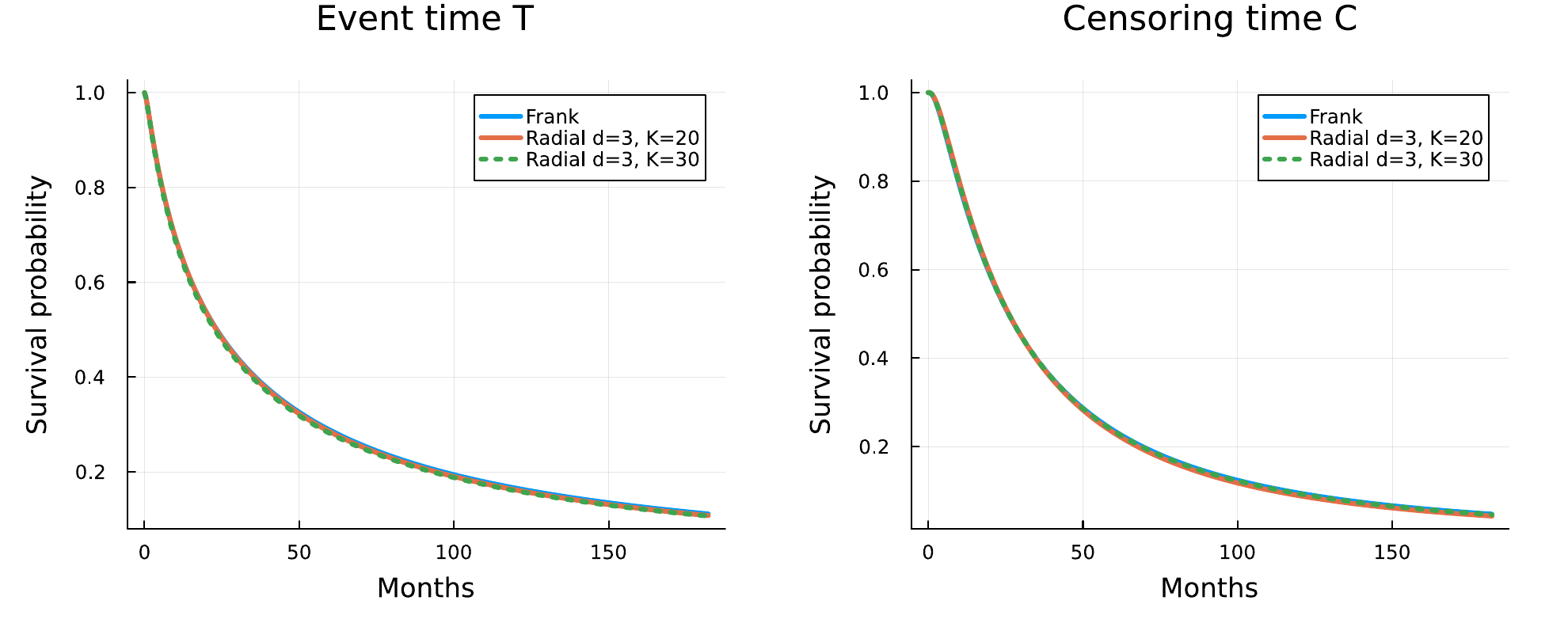}
    \caption{Fitted survival functions under LN/LN margins. The left panel
    shows the event-time survival function $S_T$ and the right panel the
    censoring-time survival function $S_C$ for Frank and the finite-radial
    models with $d=3$ and $K=20,30$.}
    \label{fig:application_margins}
\end{figure}

Finally, Figure~\ref{fig:application_margins} compares the fitted survival
functions of the latent event and censoring times. The three displayed models
produce relatively similar marginal survival curves, especially compared with
the pronounced likelihood differences in Table~\ref{tab:application_main}.
Together with Figure~\ref{fig:application_lambda}, this shows that similar
fitted marginal survival curves and Kendall's $\tau$ can coexist with
different dependence shapes. Since all parameters are fitted jointly,
these comparisons do not isolate the contribution of dependence to the
likelihood gain.

Under LN/LN margins, the $K=30$ finite-radial model has the largest
reported log-likelihood and the smallest AIC, whereas Frank has the
smallest BIC. The $K=20$ model is a less complex alternative with
an AIC below that of Frank. These comparisons concern the numerical
fits and the recorded-data model; they do not establish predictive
superiority or a causal interpretation of the fitted latent margins.

\section{Discussion}

This paper establishes identification of bounded radial Archimedean
copulas with a finite inverse radial moment under dependent censoring,
under either the distribution or survival convention fixed in advance,
and suitable parametric marginal assumptions. Normalising the upper
radial endpoint removes scale indeterminacy, while the observable
marginal curve and the functional equation identify the generator
while allowing non-differentiable generators. The Williamson representation then
identifies the radial law at fixed order. The two counterexamples in
\cref{sec:id-counterexamples} show why the marginal and inverse-moment
restrictions cannot simply be removed. This complements the general
non-identifiability results of \citet{wang2012nonidentifiability}.
The identification result allows continuous radial distributions.
It complements the strict-generator identification results of
\citet{schwarz2013identifiability,tedesco2026nonparametric} under
different identifying assumptions. Singular Archimedean copulas have
been studied independently of censoring \citep{fernandez2015singularity};
the absence of ties here distinguishes our observation scheme from
common-shock models. The numerical study uses finite atomic fits under
the distribution convention.

The simulation study separates three questions: finite-sample behaviour as the
sample size increases, sensitivity to the fitted number of atoms, and
approximation of a continuous radial law by discrete models. Its functional
criteria avoid artificial coordinatewise comparisons when the true and fitted
radial laws have different numbers of atoms. Numerical conclusions must be read
together with Monte Carlo uncertainty and optimisation diagnostics, since a
convergence code alone does not certify that a global likelihood maximum has
been found. The continuous-radial experiment also illustrates the
role of finite atomic models as approximations to richer radial laws
\citep{bacigal2017approximation,kasper2024convergence}, without
claiming that increasing the fitted number of atoms is necessarily
statistically beneficial.

The SEER application gives a complementary empirical perspective. Under
log-normal margins, radial models with $d=3$ and moderate-to-large $K$ improve
the observed-data likelihood substantially relative to classical copulas,
while AIC and BIC disagree about how much of this added flexibility is worth
retaining. The close Kendall's $\tau$ values of Frank and the best radial fits,
together with visibly different $\lambda_{\mathcal C}$ curves, show why a
one-number dependence summary is insufficient for this comparison. The
different behaviour under Weibull margins also reinforces that dependence and
margin specification must be assessed jointly.

Several limitations point to distinct follow-up problems. First,
\cref{cor:id-finite} identifies the number of distinct positive atoms in
the population under either fixed convention. The numerical
fits treat $K$ as fixed. Selecting or
regularising it in finite samples is a separate statistical problem.
The stability construction in \cref{sec:id-counterexamples} further shows
that identification does not ensure uniformly stable inversion over
increasingly rich atomic models. Sieve consistency, suitable restrictions
on radial complexity or inverse moments, and rates of estimation remain
open questions.

Second, the present identifiability and estimation framework uses fully
parametric margins. Extending the finite-radial construction to Cox,
semiparametric, transformation, or other survival models is a separate
question: the radial part of the argument may transfer, but the interaction
between dependence and margin-specific identifying information has to be
established in each setting. Finally, the likelihood becomes increasingly
non-convex as the radial representation is enriched. Direct estimators inspired
by radial/Kendall representations such as those used by
\citet{genest1993inference,genest2011inference} may eventually provide an
alternative to global likelihood optimisation or a principled data-adaptive
initialisation. Direct generator estimation for separately censored
pairs \citep{michaelides2025simulations,michaelides2026parametric} and
identification using exclusion restrictions \citep{tedesco2026nonparametric}
suggest related directions, but adapting these methods to our observation
scheme and marginal assumptions requires additional work.

\appendix

\section{Performance criteria and detailed simulation losses}
\label{app:performance_criteria}
\label{app:detailed_simulation_tables}

\subsection{Definitions}

This appendix defines the losses used in the simulation study. A positive
rescaling of a Williamson radial variable does not change its Archimedean
copula: for $a>0$, $\psi_{aR}(t)=\psi_R(t/a)$. Although the endpoint
normalisation makes direct radial and generator comparisons well defined,
we choose losses that compare these representations up to rescaling.
These losses differ from the graphical comparisons, which use each
law's own half-generator scale without further alignment.

Let $R_0$ be the true radial law and $\widehat R$ its fitted counterpart.
We fix the units using the true half-generator scale
$c_0=\psi_{R_0}^{-1}(1/2)$, writing $R_0^\circ=R_0/c_0$
and $\psi_0^\circ(t)=\psi_{R_0}(c_0t)$.
Only the fitted law is rescaled in the following infima. Our radial
Wasserstein--1 loss is
\begin{equation}
  W_{1,\mathrm{scale}}(R_0,\widehat{R})
  =\inf_{a>0}W_1(R_0^\circ,a\widehat R)
  =\inf_{a>0}\int_0^1
      \left|Q_{R_0^\circ}(u)-aQ_{\widehat R}(u)\right|\,du,
  \label{eq:radial-w1-loss}
\end{equation}
where $Q$ denotes the quantile function.
For two atomic radial laws, the minimizer is a weighted median of
the ratios of true to fitted quantiles, weighted by the fitted quantiles
and the lengths of their common quantile intervals. This yields
the exact infimum. For the continuous $\mathrm{Beta}(2,2)$ truth,
we solve the monotone first-order condition in one dimension and
evaluate the distance using its polynomial density.

Similarly, we define the scale-adjusted generator loss by
\begin{equation}
  d_{2,\psi}^{\mathrm{scale}}(\psi_0,\widehat\psi)
  =\inf_{a>0}\left\{
    \int_0^\infty
      \left[\psi_0^\circ(t)-\widehat\psi(t/a)\right]^2\,dt
    \right\}^{1/2}.
  \label{eq:generator-l2-loss}
\end{equation}
The optimal generator scale need not equal the Wasserstein-optimal
scale, so the two minimizations are performed independently.
The generator integral is split at the true and rescaled fitted
Williamson breakpoints and evaluated by adaptive quadrature.
Its scale is optimized numerically with a log-scale scan and
bounded one-dimensional refinement; thus the numerical algorithm
approximates the infimum rather than certifying a global minimum.

These scale-adjusted distances measure discrepancies of the radial
and generator equivalence classes, rather than discrepancies induced
by an arbitrary normalization of the fitted law. The true
half-generator normalization fixes their reporting units.
The copula and marginal metrics below are unchanged.

At the copula level, we approximate the uniform and $L^2$ distances
\begin{align}
  d_{\infty,\mathcal C}(\mathcal C,\widehat{\mathcal C})
  &=\sup_{(u,v)\in[0,1]^2}
    \left|\mathcal C(u,v)-\widehat{\mathcal C}(u,v)\right|,
    \label{eq:copula-uniform-loss}\\
  d_{2,\mathcal C}(\mathcal C,\widehat{\mathcal C})
  &=\left\{
    \int_0^1\!\int_0^1
    \left(\mathcal C(u,v)-\widehat{\mathcal C}(u,v)\right)^2\,du\,dv
   \right\}^{1/2}.
    \label{eq:copula-l2-loss}
\end{align}
Both are evaluated on the deterministic $101\times101$ regular grid on
$[0,1]^2$; the reported uniform distance is the maximum on this grid and the
double integral uses two-dimensional trapezoidal weights. Finally, for each margin
$j\in\{T,C\}$, marginal error is measured by
\begin{equation}
  d_{\mathrm{KS},j}(F_j,\widehat F_j)
  =\sup_{y>0}\left|F_j(y)-\widehat F_j(y)\right|.
  \label{eq:marginal-ks-loss}
\end{equation}
The reported marginal value approximates this supremum on 501 points whose
true marginal probabilities range regularly from $0.001$ to $0.999$.

\subsection{Kendall representation and numerical conventions}
\label{app:kendall-conventions}

The bivariate Williamson representation gives
$\mathcal C(U,V)=\psi(R_2)$ and
$K_{\mathcal C}(u)=\mathbb P(R_2\geq\eta(u))$, where $R_2$ denotes
the bivariate radial variable, not necessarily the original order-$d$
radial law when $d>2$. This yields \eqref{eq:kendall-lambda} with
the left derivative of $\psi$. At differentiability points the left
and right derivatives agree. At generator knots with $d=2$, the
numerical plots use $\eta(u)\psi'_+\{\eta(u)\}$, the left limit
in $u$ of $\lambda_{\mathcal C}$, and set the endpoint values to zero.
These conventions may differ from the CDF-based definition at jumps
(including at zero), but do not affect integrals of the curve.

\subsection{Numerical results}

The figures in the main text provide the primary comparison of the six loss
criteria defined above. The following transposed tables give the corresponding
Monte Carlo means and MCSEs in parentheses. Best values within each criterion
are shown in bold.

\begin{table}[H]
\centering
\caption{Losses in the bi-atomic sample-size experiment. Columns correspond
to sample sizes and rows to the six common performance criteria.}
\label{tab:sample_size_errors}
\resizebox{\textwidth}{!}{%
\begin{tabular}{rrrrr}
metric & n\_250 & n\_500 & n\_1000 & n\_2000 \\
\hline
Radial W1 (scale-opt.) & 0.1077 (0.007) & 0.0508 (0.0031) & 0.0502 (0.003) & 0.0301 (0.002) \\
Generator L2 (scale-opt.) & 0.0165 (0.001) & 0.0075 (0.0004) & 0.0072 (0.0004) & 0.0043 (0.0003) \\
Copula sup & 0.0294 (0.0018) & 0.0151 (0.0009) & 0.0149 (0.0009) & 0.0091 (0.0006) \\
Copula L2 & 0.0103 (0.0006) & 0.0048 (0.0003) & 0.0047 (0.0003) & 0.0028 (0.0002) \\
Margin T KS & 0.0479 (0.0029) & 0.0277 (0.0017) & 0.0262 (0.0017) & 0.0174 (0.0012) \\
Margin C KS & 0.0295 (0.0018) & 0.0218 (0.0012) & 0.0161 (0.001) & 0.0121 (0.0007) \\
\end{tabular}
}
\end{table}

\begin{table}[H]
\centering
\caption{Losses under misspecification of the number of radial atoms. The
true distribution has $K_{\mathrm{true}}=3$ atoms.}
\label{tab:K_specification_errors}
\resizebox{\textwidth}{!}{%
\begin{tabular}{rrrr}
metric & K\_fit\_2 & K\_fit\_3 & K\_fit\_4 \\
\hline
Radial W1 (scale-opt.) & 0.6975 (0.0084) & 0.6807 (0.0509) & 0.8028 (0.056) \\
Generator L2 (scale-opt.) & 0.0208 (0.001) & 0.0429 (0.0116) & 0.0483 (0.0085) \\
Copula sup & 0.0212 (0.001) & 0.0227 (0.0012) & 0.03 (0.0016) \\
Copula L2 & 0.0086 (0.0004) & 0.0096 (0.0006) & 0.0135 (0.0008) \\
Margin T KS & 0.0219 (0.0013) & 0.024 (0.0013) & 0.0309 (0.0019) \\
Margin C KS & 0.018 (0.0011) & 0.0193 (0.0012) & 0.0248 (0.0016) \\
\end{tabular}
}
\end{table}

\begin{table}[H]
\centering
\caption{Losses in the continuous $\mathrm{Beta}(2,2)$ radial experiment.
Columns correspond to fitted values of $K$. Entries are estimated losses with
MCSEs in parentheses.}
\label{tab:continuous_radial_errors}
\resizebox{\textwidth}{!}{%
\begin{tabular}{rrrrr}
metric & K\_fit\_5 & K\_fit\_10 & K\_fit\_20 & K\_fit\_30 \\
\hline
Radial W1 (scale-opt.) & 0.5998 (0.0163) & 0.3697 (0.01) & 0.4295 (0.0122) & 0.418 (0.0124) \\
Generator L2 (scale-opt.) & 0.0733 (0.0051) & 0.0344 (0.0019) & 0.0543 (0.0024) & 0.0529 (0.0023) \\
Copula sup & 0.0968 (0.0024) & 0.043 (0.0021) & 0.0476 (0.0014) & 0.0451 (0.0014) \\
Copula L2 & 0.0378 (0.001) & 0.0162 (0.0009) & 0.0213 (0.0008) & 0.0206 (0.0008) \\
Margin T KS & 0.1211 (0.0045) & 0.0568 (0.0025) & 0.0448 (0.0018) & 0.0428 (0.0021) \\
Margin C KS & 0.0643 (0.0039) & 0.0406 (0.0021) & 0.0373 (0.002) & 0.0355 (0.0021) \\
\end{tabular}
}
\end{table}

\section{Complete SEER application model comparison}
\label{app:application_full_table}

Table~\ref{tab:application_full} reports the complete fitted grid used for the
SEER sensitivity analysis, including Williamson orders $d=2,3$ and
$K\in\{2,3,5,10,20,30\}$ for the finite-radial model.

\begin{table}[H]
\centering
\caption{Complete SEER model comparison across both marginal specifications
and the full finite-radial $d$--$K$ grid. Within each marginal specification,
bold entries identify the largest log-likelihood and the smallest AIC and BIC.}
\label{tab:application_full}
\resizebox{\textwidth}{!}{%
\begin{tabular}{llrrrrrr}
\toprule
Margins & Model & $d$ & $K$ & $q$ & log-lik. & AIC & BIC \\
\midrule
LN/LN & Independence & -- & -- & 4 & -11642.25 & 23292.51 & 23315.38 \\
LN/LN & Clayton & -- & -- & 5 & -11634.39 & 23278.78 & 23307.37 \\
LN/LN & Frank & -- & -- & 5 & -11353.06 & 22716.13 & \textbf{22744.71} \\
LN/LN & Gumbel & -- & -- & 5 & -11390.69 & 22791.39 & 22819.97 \\
LN/LN & Gaussian & -- & -- & 5 & -11495.72 & 23001.44 & 23030.03 \\
LN/LN & Finite radial & 2 & 2 & 6 & -11632.31 & 23276.61 & 23310.91 \\
LN/LN & Finite radial & 2 & 3 & 8 & -11596.25 & 23208.51 & 23254.24 \\
LN/LN & Finite radial & 2 & 5 & 12 & -11538.72 & 23101.43 & 23170.03 \\
LN/LN & Finite radial & 2 & 10 & 22 & -11481.85 & 23007.7 & 23133.47 \\
LN/LN & Finite radial & 2 & 20 & 42 & -11494.91 & 23073.82 & 23313.91 \\
LN/LN & Finite radial & 2 & 30 & 62 & -11486.86 & 23097.72 & 23452.14 \\
LN/LN & Finite radial & 3 & 2 & 6 & -11558.6 & 23129.21 & 23163.51 \\
LN/LN & Finite radial & 3 & 3 & 8 & -11521.39 & 23058.77 & 23104.5 \\
LN/LN & Finite radial & 3 & 5 & 12 & -11424.15 & 22872.29 & 22940.89 \\
LN/LN & Finite radial & 3 & 10 & 22 & -11334.47 & 22712.93 & 22838.69 \\
LN/LN & Finite radial & 3 & 20 & 42 & -11305.66 & 22695.32 & 22935.41 \\
LN/LN & Finite radial & 3 & 30 & 62 & \textbf{-11258.51} & \textbf{22641.02} & 22995.44 \\
\midrule
W/W & Independence & -- & -- & 4 & -11582.26 & 23172.51 & 23195.38 \\
W/W & Clayton & -- & -- & 5 & -11579.74 & 23169.48 & 23198.06 \\
W/W & Frank & -- & -- & 5 & \textbf{-11371.03} & \textbf{22752.07} & \textbf{22780.65} \\
W/W & Gumbel & -- & -- & 5 & -11416.58 & 22843.16 & 22871.74 \\
W/W & Gaussian & -- & -- & 5 & -11418.01 & 22846.02 & 22874.61 \\
W/W & Finite radial & 2 & 2 & 6 & -11753.86 & 23519.71 & 23554.01 \\
W/W & Finite radial & 2 & 3 & 8 & -11750.89 & 23517.77 & 23563.5 \\
W/W & Finite radial & 2 & 5 & 12 & -11658.78 & 23341.56 & 23410.16 \\
W/W & Finite radial & 2 & 10 & 22 & -11596.61 & 23237.23 & 23362.99 \\
W/W & Finite radial & 2 & 20 & 42 & -11546.95 & 23177.91 & 23418.0 \\
W/W & Finite radial & 2 & 30 & 62 & -11522.5 & 23169.0 & 23523.42 \\
W/W & Finite radial & 3 & 2 & 6 & -11574.78 & 23161.56 & 23195.86 \\
W/W & Finite radial & 3 & 3 & 8 & -11488.13 & 22992.26 & 23037.99 \\
W/W & Finite radial & 3 & 5 & 12 & -11469.22 & 22962.43 & 23031.03 \\
W/W & Finite radial & 3 & 10 & 22 & -11435.35 & 22914.7 & 23040.46 \\
W/W & Finite radial & 3 & 20 & 42 & -11418.84 & 22921.67 & 23161.76 \\
W/W & Finite radial & 3 & 30 & 62 & -11412.65 & 22949.29 & 23303.71 \\
\bottomrule
\end{tabular}
}
\end{table}

\newpage

\bibliography{refs}

\end{document}